\documentclass[11pt,a4paper]{article}
\usepackage[T1]{fontenc}
\usepackage{authblk}
\usepackage{lmodern,amsmath,amssymb,amsthm,mathtools,microtype}
\usepackage[margin=25mm]{geometry}
\usepackage{xcolor}
\usepackage[colorlinks=true,allcolors=black]{hyperref}
\usepackage{enumitem,needspace}
\setlist[enumerate]{itemsep=2pt,topsep=4pt}
\AtBeginDocument{%
  \setlength{\abovedisplayskip}{8pt plus 2pt minus 3pt}%
  \setlength{\belowdisplayskip}{8pt plus 2pt minus 3pt}%
  \setlength{\abovedisplayshortskip}{0pt plus 2pt}%
  \setlength{\belowdisplayshortskip}{5pt plus 2pt minus 2pt}%
}
\newtheorem{theorem}{Theorem}[section]
\newtheorem{lemma}[theorem]{Lemma}
\newtheorem{proposition}[theorem]{Proposition}
\newtheorem{corollary}[theorem]{Corollary}
\newtheorem{problem}[theorem]{Problem}
\theoremstyle{definition}
\newtheorem{assumption}[theorem]{Assumption}
\theoremstyle{remark}
\newtheorem{remark}{Remark}[section]
\numberwithin{equation}{section}
\newcommand{\Om}{\Omega}
\newcommand{\tr}{\operatorname{Tr}}
\newcommand{\DD}{\mathcal D}
\newcommand{\R}{\mathbb R}
\newcommand{\C}{\mathbb C}
\newcommand{\dd}{\,\mathrm d}

\begin{document}

\title{Joint Recovery of Optical Coefficients and Fluorescence Lifetime Mixtures from a Single Encoded Illumination}

\author[1]{Chunlong Sun\thanks{sunchunlong@nuaa.edu.cn}}

\affil[1]{School of Mathematics, Nanjing University of Aeronautics and Astronautics, Nanjing 211106, Jiangsu, China}

\date{}

\maketitle
\enlargethispage{2pt}
\begin{abstract}
We prove uniqueness for a three-dimensional coupled diffusion system
with memory under a single nonnegative encoded illumination. For known Lipschitz
diffusion coefficients and bounded absorption coefficients, the
emission flux on the entire boundary over a finite time interval
determines the unknown finite number of fluorescence components
and their spatially varying lifetimes and weights. For continuous
nonnegative weights and continuous ordered positive decay rates,
it suffices that all weights be positive and the rates pairwise
distinct on a common dense set. This condition is sharp for recovery
of all fields. Under a known spectral calibration, the excitation
and emission fluxes jointly determine the lifetime mixture and the
optical coefficients at both wavelengths without prior boundary
information on the diffusion coefficients.
\end{abstract}
\section{Introduction}\label{sec:intro}
Fluorescence lifetimes reflect the local molecular
environment~\cite{Lakowicz1992,Torrado2024}. In turbid media,
lifetime contrast helps localize fluorophores~\cite{Kumar2005,Kumar2006}
and distinguish those with overlapping emission spectra~\cite{Raymond2010}.
Time-resolved measurements have also been used to estimate
fluorophore distributions and lifetimes jointly~\cite{Alvarez2009}.
Both molecular relaxation and light propagation shape the measured
signal. We ask when boundary data from one encoded illumination
uniquely determine the lifetime mixture and the optical coefficients
of the medium.

We model light propagation by diffusion equations with Robin
boundary conditions~\cite{Arridge1999,EFS}, allowing the optical
coefficients to differ between the excitation and emission
wavelengths~\cite{LinFT2010}. Molecular relaxation enters through
a memory kernel in the emission source. Each lifetime sets the
decay time of one exponential in this kernel~\cite[Eq.~(2)]{Kumar2006}.

Let $\Om\subset\R^3$ be a bounded connected domain with $C^\infty$
boundary and outward unit normal $\nu$. Fix $T>0$ and prescribe a
boundary illumination $g$ on $\partial\Om\times(0,T)$.
The emission field $u_m$ satisfies
\begin{equation}\label{eq:intro-emission}
 \begin{cases}
 c_m^{-1}\partial_tu_m+\mathcal L_mu_m=S_g(x,t) &\text{in }\Om\times(0,T),\\
 u_m=0&\text{in }\Om\times\{0\},\\
 B_mu_m=0&\text{on }\partial\Om\times(0,T),\\
 \end{cases}
\end{equation}
and the excitation field $u_e$ satisfies
\begin{equation}\label{eq:excitation}
 \begin{cases}
 c_e^{-1}\partial_tu_e+\mathcal L_eu_e=0&\text{in }\Om\times(0,T),\\
 u_e=0&\text{in } \Om\times\{0\},\\
 B_eu_e=g(x,t)&\text{on }\partial\Om\times(0,T),\\
 \end{cases}
\end{equation}
where, for $\ell\in\{e,m\}$,
\begin{equation}\label{eq:operator}
 \mathcal L_\ell v=-\nabla\cdot(D_\ell\nabla v)+q_\ell v,
 \qquad B_\ell v=D_\ell\partial_\nu v+v.
\end{equation}
The propagation speeds $c_e,c_m>0$ are known. For each
$\ell\in\{e,m\}$, the diffusion coefficient $D_\ell$ and the
absorption coefficient $q_\ell$ are real-valued and satisfy
\begin{equation}\label{eq:coeff}
 D_\ell\in W^{1,\infty}(\Om),\quad
 0<D_{\ell,-}\le D_\ell\le D_{\ell,+},\qquad
 q_\ell\in L^\infty(\Om),\quad q_\ell\ge0 .
\end{equation}
We use the Lipschitz representative of $D_\ell$ on $\overline\Om$
and interpret the bounds on $q_\ell$ almost everywhere in $\Om$.
The excitation field drives the emission equation through the source
\begin{equation}\label{eq:general-source}
 S_g(x,t)=\sum_{k=1}^Kp_k(x)z_k(x,t),
\end{equation}
where
\begin{equation}\label{eq:z-source}
 z_k(x,t)=\int_0^t e^{-\lambda_k(x)(t-r)}u_e(x,r)\dd r, \qquad \lambda_k=\tau_k^{-1}>0.
\end{equation}
Equivalently, $\partial_tz_k+\lambda_kz_k=u_e$ with $z_k(0)=0$.
For a mixture of $K\ge1$ components, the memory kernel and emission
source take the form
\[
 \mathcal K(x,t):=\sum_{k=1}^K p_k(x)e^{-\lambda_k(x)t},
 \qquad S_g(x,t)=\int_0^t\mathcal K(x,t-r)u_e(x,r)\dd r.
\]
We parametrize each lifetime $\tau_k$ by its decay rate $\lambda_k$.
The nonnegative weights $p_k$ are amplitudes and need not sum to one.

For a nonempty open set $I\subseteq(0,T)$, we observe the outgoing
emission flux
\begin{equation}\label{measure}
 -D_m\partial_\nu u_m\big|_{\partial\Om\times I}
\end{equation}
in $L^2(\partial\Om\times I)$. We first take the optical coefficients
to be known.

\begin{problem}\label{prob:inverse}
Given $\Om$, $c_e,c_m$, and both pairs of optical coefficients
$(D_e,q_e)$ and $(D_m,q_m)$, determine the fluorescence lifetime mixture
\[
\theta:=(K,(p_k)_{k=1}^K,(\lambda_k)_{k=1}^K)
\]
from the emission flux~\eqref{measure} for a prescribed family of
boundary illuminations $g$.
\end{problem}

When the optical coefficients are unknown, the excitation flux
provides information on $D_e$ and $q_e$ independently of the mixture.
At steady state, distinct pairs can yield the same boundary
data~\cite{Arridge1998}, although uniqueness holds for piecewise
constant diffusion and piecewise analytic absorption~\cite{Harrach2009}.

Time dependence offers a way to separate the two coefficients by
varying the Laplace parameter. A related use of spectral information
arises in acoustic scattering, where Cakoni, Meng, and
Zhou~\cite{CMZ2025} constructed a regularized inverse Born series
for two Helmholtz coefficients from full far-field data at two
wavenumbers. Here one encoded illumination gives access to the
excitation Robin-to-Dirichlet maps at two distinct positive Laplace
parameters. These maps determine $D_e$ and $q_e$ without prior
boundary information on $D_e$. To relate this information to the
emission equation, we introduce a spectral calibration linking the
two wavelengths.

\begin{problem}\label{prob:joint-background}
Given $\Om$, $c_e,c_m$, and the spectral calibration in
Assumption~\ref{ass:joint-background}, determine the joint parameter
\[
\Theta:=(D_e,q_e,D_m,q_m,\theta)
\]
from the excitation and emission fluxes $-D_e\partial_\nu u_e$ and
$-D_m\partial_\nu u_m$ on $\partial\Om\times(0,T)$ generated by a
single encoded illumination $g$.
\end{problem}

In both problems the unknown mixture enters through the emission
source. Parabolic inverse source problems have been studied for
separable sources~\cite{KLY}, semidiscrete sources~\cite{Lin2022},
and point sources of time-dependent strength~\cite{Qiu2025}.
In fluorescence tomography, Sun and
Zhang~\cite{SZ-IP} considered sources that are piecewise constant
in time on a prescribed partition. For instantaneous coupling,
Li and Sun~\cite[Theorem~1]{LiSun} recovered a common diffusion
coefficient together with background and fluorescence absorption,
assuming that the candidate diffusion coefficients have the same
gradient on the boundary.

The source in~\eqref{eq:general-source}--\eqref{eq:z-source}
depends on the entire excitation history. Even the number of
exponentials in the memory kernel is unknown. A related question
arises in multi-term fractional diffusion, where Jin and
Kian~\cite{JinKian2021} identified the number of terms, their
fractional orders, and their constant weights under nondegeneracy
and normalization assumptions.

Spatial variation introduces a further ambiguity. Even if the kernel
is known, a vanishing weight hides the corresponding lifetime, and
coincident lifetimes reveal only the sum of their weights.
Assumption~\ref{ass:full-spatial} rules out both degeneracies on a
common dense set, so continuity determines the missing values.
If either degeneracy persists on an open set, uniqueness can fail
even with complete boundary data.

A separate question is how much information one illumination can
supply.
For the fractional Calder\'on problem, Ghosh, R\"uland, Salo, and
Uhlmann~\cite[Theorem~1]{GRSU2020} showed that one exterior
measurement for a nonzero input supported away from the domain
determines a continuous potential under a nonresonance condition.
In evolution equations, a single input can probe the medium with
successive spatial profiles. Helin et al.~\cite{Helin2020}
recovered a closed manifold up to isometry from local heat
measurements for one specially chosen interior source. For
fractional diffusion, Kian et al.~\cite{KLLY2021} encoded countably
many spatial profiles in a single Dirichlet input.

In the present system, the memory kernel prolongs the response to
each spatial profile beyond the activation of the next. We show
that these overlapping responses can still be separated. This
reduces recovery from one nonnegative encoded illumination
(Theorem~\ref{thm:single-full}) to recovery from a full family of
illuminations (Theorem~\ref{thm:full-spatial}). The design is
independent of all unknown fields and requires no upper bound on $K$.

Joint recovery does not require identification of the individual
constituent concentrations. Under Assumption~\ref{ass:joint-background},
any two concentration fields with the same excitation coefficients
also yield the same emission coefficients. The excitation flux
therefore fixes both pairs of optical coefficients, reducing
Problem~\ref{prob:joint-background} to Problem~\ref{prob:inverse}
for the same illumination (Theorem~\ref{thm:joint-wavelength-backgrounds}).

Section~\ref{sec:prelim} develops the forward estimates and Laplace
transform identities. Sections~\ref{sec:uniqueness}
and~\ref{sec:joint-background} address
Problems~\ref{prob:inverse} and~\ref{prob:joint-background},
respectively. Section~\ref{sec:conclusion} discusses open questions.
Appendix~\ref{app:optical-ambiguity} gives a counterexample to joint
uniqueness when the spectral inclusion fails.
\section{Forward problem and preliminary lemmas}\label{sec:prelim}

We first derive estimates for a Robin heat equation and then apply
them to the coupled system. Throughout this section the optical
coefficients are fixed and satisfy~\eqref{eq:coeff}.

Unless otherwise stated, the Lebesgue and Sobolev spaces on $\Om$
and $\partial\Om$ are complex. We write $\tr$ for the boundary trace
and take the inner product $(u,v)_{L^2(\Om)}=\int_\Om u\overline v\dd x$
to be linear in the first argument. Constants denoted by $C$ may
change from line to line.

For $\ell\in\{e,m\}$, let $A_\ell$ denote the homogeneous Robin realization
of $\mathcal L_\ell$ in $L^2(\Om)$. We show that
\begin{equation}\label{eq:domain}
 \DD(A_\ell)=\{v\in H^2(\Om):B_\ell v=0\text{ on }\partial\Om\},
 \qquad A_\ell v=\mathcal L_\ell v.
\end{equation}
Consider the associated forms
\begin{equation}\label{eq:form}
 \mathfrak a_\ell(v,w)
 =\int_\Om(D_\ell\nabla v\cdot\nabla\overline w+q_\ell v\overline w)\dd x
  +\int_{\partial\Om}v\overline w\dd\sigma,
 \quad v,w\in H^1(\Om).
\end{equation}
The boundary term makes these forms coercive even when $q_\ell$
vanishes identically. Indeed, the trace Poincar\'e inequality gives
\[
 \|v\|_{L^2(\Om)}^2\le C_\Om\left(
 \|\nabla v\|_{L^2(\Om)}^2+\|\tr v\|_{L^2(\partial\Om)}^2\right),
 \qquad v\in H^1(\Om).
\]
Otherwise, a sequence with unit $L^2(\Om)$ norm would have gradients
and traces tending to zero in $L^2$. By compactness, a subsequence
would converge in $L^2(\Om)$ and hence in $H^1(\Om)$ to a constant
with zero trace, contradicting the normalization. Thus the form norm
is equivalent to the $H^1$ norm. The representation theorem for
closed symmetric forms gives a strictly positive self-adjoint
operator $A_\ell$ with compact resolvent, since
$H^1(\Om)\hookrightarrow L^2(\Om)$ is compact. Its lowest eigenvalue is
\[
 \mu_\ell:=\inf_{0\ne v\in H^1(\Om)}
       \frac{\mathfrak a_\ell(v,v)}{\|v\|_{L^2(\Om)}^2}>0,
 \qquad \ell\in\{e,m\}.
\]
We use the graph norm
\[
 \|v\|_{\DD(A_\ell)}
 :=\bigl(\|v\|_{L^2(\Om)}^2+\|A_\ell v\|_{L^2(\Om)}^2\bigr)^{1/2}.
\]
To prove~\eqref{eq:domain}, let $v\in H^1(\Om)$ solve the weak
Robin problem with $\mathcal L_\ell v=F\in L^2(\Om)$ and
$B_\ell v=g\in H^{1/2}(\partial\Om)$. Since
$D_\ell^{-1}\in W^{1,\infty}(\Om)$, testing with $\psi/D_\ell$
for $\psi\in H^1(\Om)$ gives
\[
 -\Delta v=D_\ell^{-1}
   (F+\nabla D_\ell\cdot\nabla v-q_\ell v)\in L^2(\Om),\qquad
 \partial_\nu v=D_\ell^{-1}(g-\tr v)\in H^{1/2}(\partial\Om).
\]
The second identity holds initially in $H^{-1/2}(\partial\Om)$
for the weak Neumann trace. Its right-hand side belongs to
$H^{1/2}(\partial\Om)$ because the Lipschitz trace of $D_\ell^{-1}$
acts by multiplication on this space. We apply the local Neumann
estimate of~\cite[Theorem~4.18(ii)]{McLean} with $r=0$ to
$(-\Delta+1)v$ and take both nested balls to contain $\overline\Om$.
This yields
\begin{equation}\label{eq:robin-H2}
 \|v\|_{H^2(\Om)}
 \le C\bigl(\|F\|_{L^2(\Om)}+\|g\|_{H^{1/2}(\partial\Om)}
                  +\|v\|_{H^1(\Om)}\bigr).
\end{equation}
For $v\in\DD(A_\ell)$ we have $F=A_\ell v$ and $g=0$, so
coercivity and~\eqref{eq:robin-H2} give
$\|v\|_{H^2(\Om)}\le C\|A_\ell v\|_{L^2(\Om)}$.
The weak boundary condition now holds in the usual trace sense.
Conversely, Green's identity places every $H^2(\Om)$ function
satisfying $B_\ell v=0$ in $\DD(A_\ell)$, proving~\eqref{eq:domain}.
Since $\mathcal L_\ell$
maps $H^2(\Om)$ continuously into $L^2(\Om)$, the graph norm is
equivalent to the $H^2$ norm on $\DD(A_\ell)$. The trace theorem gives
\begin{equation}\label{eq:tracebound}
 \|\tr v\|_{L^2(\partial\Om)}\le C\|v\|_{H^2(\Om)}
 \le C'\|v\|_{\DD(A_\ell)},\qquad v\in\DD(A_\ell).
\end{equation}
For $s\ge0$ and $t\ge0$, define the resolvents and heat semigroups by
\begin{equation}\label{def:Rs}
 R_\ell(s):=(A_\ell+s/c_\ell)^{-1},\qquad
 E_\ell(t):=e^{-c_\ell tA_\ell},\qquad \ell\in\{e,m\}.
\end{equation}
The bound $A_\ell\ge\mu_\ell$ and the spectral theorem give
\begin{equation}\label{eq:semigroupbound}
 \begin{cases}
 \begin{aligned}
 \|E_\ell(t)v\|_{L^2(\Om)}
 &\le e^{-c_\ell \mu_\ell t}\|v\|_{L^2(\Om)},
 &&v\in L^2(\Om),\\
 \|E_\ell(t)v\|_{\DD(A_\ell)}
 &\le e^{-c_\ell \mu_\ell t}\|v\|_{\DD(A_\ell)},
 &&v\in\DD(A_\ell).
 \end{aligned}
 \end{cases}
\end{equation}
For $t>0$, spectral calculus gives
$\|E_\ell'(t)\|_{\mathcal L(L^2(\Om))}
=\|c_\ell A_\ell E_\ell(t)\|_{\mathcal L(L^2(\Om))}
\le\sup_{r\ge0}r e^{-tr}=1/(\mathrm e t)$.
Since $0$ lies in the resolvent set of $-c_\ell A_\ell$,
the equivalence of \textup{(a)} and \textup{(d)}
in~\cite[Chapter~2, Theorem~5.2]{Pazy} implies that $E_\ell$ is analytic.

When an illumination is specified for all $t>0$, uniqueness on
successive finite intervals defines an auxiliary solution that
agrees with the measured solution on $(0,T)$. We distinguish its
full Laplace transform from the finite-time transform by writing
\begin{equation}
 \widehat u(s):=\int_0^\infty e^{-st}u(t)\dd t,
 \qquad
 \widehat u_T(s):=\int_0^T e^{-st}u(t)\dd t.
\end{equation}
We use the full transform of an observed response only after
extending equality of the responses to all positive times by
analyticity. The transformed equations involve the following
Robin solution operator.

\begin{lemma}\label{lem:regular-excitation}
For each $\ell\in\{e,m\}$, $s\ge0$, and
$\varphi\in H^{1/2}(\partial\Om)$, there is a unique
$P_\ell(s)\varphi\in H^2(\Om)$ satisfying
\begin{equation*}
 \begin{cases}
  (\mathcal L_\ell+s/c_\ell)P_\ell(s)\varphi=0 &\text{in }\Om,\\
  B_\ell P_\ell(s)\varphi=\varphi &\text{on }\partial\Om,
 \end{cases}
\end{equation*}
and
\[
 \|P_\ell(s)\varphi\|_{H^2(\Om)}\le C_s\|\varphi\|_{H^{1/2}(\partial\Om)}.
\]
If $v=P_\ell(0)\varphi$, then
\begin{equation}\label{eq:shift-lifting}
 P_\ell(s)\varphi=v-\frac{s}{c_\ell}R_\ell(s)v.
\end{equation}
\end{lemma}
\begin{proof}
The form $\mathfrak a_\ell+(s/c_\ell)(\cdot,\cdot)_{L^2(\Om)}$ is coercive on
$H^1(\Om)$. Lax--Milgram gives a unique weak solution $u$ with
$\|u\|_{H^1(\Om)}\le C_s\|\varphi\|_{H^{1/2}(\partial\Om)}$ for the boundary functional
$\int_{\partial\Om}\varphi\overline\psi\dd\sigma$.
With $F=-(s/c_\ell)u$ and $g=\varphi$, estimate~\eqref{eq:robin-H2}
gives the stated $H^2(\Om)$ bound. Finally,
$R_\ell(s)v\in\DD(A_\ell)$ and
\[
 (\mathcal L_\ell+s/c_\ell)v=(s/c_\ell)v,\qquad
 (\mathcal L_\ell+s/c_\ell)R_\ell(s)v=v.
\]
Thus $v-(s/c_\ell)R_\ell(s)v$ solves the shifted equation and has the same Robin datum
as $P_\ell(s)\varphi$. Uniqueness proves~\eqref{eq:shift-lifting}.
\end{proof}

The boundary lifting gives the following result for the heat equation.

\begin{proposition}\label{prop:general-heat}
Fix $\ell\in\{e,m\}$ and $T>0$. Let
$u_0\in L^2(\Om)$, $g\in C^1([0,T];H^{1/2}(\partial\Om))$, and $F\in C([0,T];L^2(\Om))$.
Consider the initial boundary value problem
\begin{equation}\label{eq:general-heat}
 \begin{cases}
 c_\ell^{-1}\partial_tu+\mathcal L_\ell u=F &\text{in }\Om\times(0,T),\\
 u=u_0 &\text{in }\Om\times\{0\},\\
 B_\ell u=g &\text{on }\partial\Om\times(0,T).
 \end{cases}
\end{equation}
Set $v(t)=P_\ell(0)g(t)$ and $w_0=u_0-v(0)$.
There is a unique lifted mild solution $u=v+w$, where $w$ is the
mild solution in $L^2(\Om)$ with homogeneous Robin boundary
condition and forcing $c_\ell F-v'$. Explicitly,
\begin{equation}\label{eq:general-lifting}
 \begin{cases}
 \begin{aligned}
 u(t)&=v(t)+w(t),\\
 w(t)&=E_\ell(t)w_0+
       \int_0^tE_\ell(t-r)\bigl(c_\ell F(r)-v'(r)\bigr)\dd r.
 \end{aligned}
\end{cases}
\end{equation}
In particular, $u\in C([0,T];L^2(\Om))$ and
\begin{equation}\label{eq:general-heat-bound}
 \|u\|_{C([0,T];L^2(\Om))}
 \le C_T\bigl(\|u_0\|_{L^2(\Om)}+\|g\|_{C^1([0,T];H^{1/2}(\partial\Om))}
                        +\|F\|_{C([0,T];L^2(\Om))}\bigr).
\end{equation}
The map $(u_0,g,F)\mapsto u$ is linear and causal. If the data additionally satisfy
\[
 g\in C^2([0,T];H^{1/2}(\partial\Om)),\qquad
 F\in C^1([0,T];L^2(\Om)),
\]
then $u\in C((0,T];H^2(\Om))\cap C^1((0,T];L^2(\Om))$.
Equation~\eqref{eq:general-heat} holds strongly in $L^2(\Om)$ for positive
time, and the Robin condition holds in the trace sense.
If $u_0\in H^2(\Om)$ and $B_\ell u_0=g(0)$, the same regularity
holds up to $t=0$.
\end{proposition}
\begin{proof}
Lemma~\ref{lem:regular-excitation} gives
$v\in C^1([0,T];H^2(\Om))$, $\mathcal L_\ell v=0$, and
$B_\ell v=g$. Subtracting $v$ leads to
\[
 w'+c_\ell A_\ell w=c_\ell F-v',\qquad w(0)=w_0.
\]
The mild solution formula~\cite[Chapter~4, Definition~2.3]{Pazy}
gives~\eqref{eq:general-lifting}, including linearity and causality.
Strong continuity yields the initial condition. The semigroup and
lifting estimates imply~\eqref{eq:general-heat-bound}.

For the stronger regularity, $F_\ast:=c_\ell F-v'$ belongs to
$C^1([0,T];L^2(\Om))$. Since $A_\ell^{-1}F_\ast\in
C^1([0,T];\DD(A_\ell))$, we may differentiate in $L^2(\Om)$ to obtain
\[
 \frac{\mathrm d}{\mathrm d r}\bigl(E_\ell(t-r)A_\ell^{-1}F_\ast(r)\bigr)
 =c_\ell E_\ell(t-r)F_\ast(r)
  +E_\ell(t-r)A_\ell^{-1}F_\ast'(r).
\]
Integrating from $0$ to $t$ and using~\eqref{eq:general-lifting} gives
\begin{equation}\label{eq:general-lifting-graph}
 w(t)=E_\ell(t)w_0+\frac1{c_\ell}A_\ell^{-1}
 \left[F_\ast(t)-E_\ell(t)F_\ast(0)
       -\int_0^tE_\ell(t-r)F_\ast'(r)\dd r\right].
\end{equation}
The bracket is continuous in $L^2(\Om)$ and vanishes at zero.
Boundedness of $A_\ell^{-1}:L^2(\Om)\to\DD(A_\ell)$ and analytic
smoothing give $w\in C((0,T];\DD(A_\ell))$. Since $F_\ast$ is
H\"older continuous, \cite[Chapter~4, Corollary~3.3]{Pazy} yields
$w'=F_\ast-c_\ell A_\ell w$ on $(0,T)$. The right-hand side extends
continuously to $T$ and equals the left derivative there.
Adding $v$ recovers the strong equation and the Robin condition.
If $u_0\in H^2(\Om)$ and $B_\ell u_0=g(0)$, then $w_0\in\DD(A_\ell)$.
Continuity in the graph norm at $t=0$ follows from
\eqref{eq:general-lifting-graph}. The differentiability assertion
at $t=0$ follows from~\cite[Chapter~4, Theorem~3.5(i)--(ii)]{Pazy}.
\end{proof}

We will also use the excitation trace for $C^1$ illuminations.
Indeed, $\DD(A_e^{1/2})=H^1(\Om)$ by~\eqref{eq:form}, and spectral
calculus gives $\|A_e^{1/2}E_e(t)\|_{\mathcal L(L^2(\Om))}\le Ct^{-1/2}$.
For the excitation equation, $w_0=-P_e(0)g(0)\in H^1(\Om)$.
The semigroup is strongly continuous on this form domain, and the
bound above is integrable at zero. Thus~\eqref{eq:general-lifting}
gives $u_e\in C([0,T];H^1(\Om))$. We interpret the excitation flux
for such inputs via the Robin condition as $\tr u_e-g$.

For the mixture $\theta$ in Problem~\ref{prob:inverse}, write
$u_m[g,\theta]$ for the emission field with zero initial data and set
\begin{equation}\label{measure-g}
 M^\theta[g](t):=\tr u_m[g,\theta](t).
\end{equation}
The homogeneous Robin condition identifies this trace with the flux
in~\eqref{measure}.

\begin{proposition}\label{prop:general-input}
Let $K\ge1$ be finite, $p_k\in L^\infty(\Om)$, and
$0\le\lambda_k\le\beta<\infty$ almost everywhere in $\Om$,
with measurable $\lambda_k$. Here and in
Corollary~\ref{cor:general-transform} we allow zero decay rates
in the integral in~\eqref{eq:z-source}.
For every $T>0$ and $g\in C^1([0,T];H^{1/2}(\partial\Om))$,
the coupled diffusion system
\eqref{eq:intro-emission}--\eqref{eq:z-source} has a unique solution
in which $u_e$ is the lifted mild solution of
Proposition~\ref{prop:general-heat}. Moreover,
\[
 u_e\in C([0,T];L^2(\Om)), \quad u_m\in C([0,T];\DD(A_m))\cap C^1([0,T];L^2(\Om)).
\]
The emission flux depends linearly and causally on $g$ and satisfies
\begin{equation}\label{eq:general-input-bound}
 \|M^\theta[g]\|_{C([0,T];L^2(\partial\Om))}
 \le C_{\theta,T}\|g\|_{C^1([0,T];H^{1/2}(\partial\Om))}.
\end{equation}
If $g\in C^2([0,T];H^{1/2}(\partial\Om))$, then
$u_e\in C((0,T];H^2(\Om))\cap C^1((0,T];L^2(\Om))$.
If also $g(0)=0$, this excitation regularity extends to zero.
\end{proposition}
\begin{proof}
Apply Proposition~\ref{prop:general-heat} with $\ell=e$, $F=0$,
and $u_0=0$. In particular,
\[
 \|u_e\|_{C([0,T];L^2(\Om))}\le C_T\|g\|_{C^1([0,T];H^{1/2}(\partial\Om))}.
\]
Multiplication by each $\lambda_k$ is bounded on $L^2(\Om)$.
Thus~\eqref{eq:z-source} gives the unique solution of
$z_k'=u_e-\lambda_k z_k$ with $z_k(0)=0$, and
\[
 \sum_{k=1}^K\|z_k\|_{C^1([0,T];L^2(\Om))}
 \le C_{K,\beta,T}\|u_e\|_{C([0,T];L^2(\Om))}.
\]
Thus $S_g=\sum_kp_kz_k\in C^1([0,T];L^2(\Om))$, $S_g(0)=0$, and
\[
 \|S_g\|_{C^1([0,T];L^2(\Om))}
 \le C_{\theta,T}\|g\|_{C^1([0,T];H^{1/2}(\partial\Om))}.
\]
For the emission equation with homogeneous Robin data, zero initial
state, and a general source $F\in C^1([0,T];L^2(\Om))$, formula
\eqref{eq:general-lifting-graph} gives
\begin{equation}\label{eq:variable-graph}
 u_m(t)=A_m^{-1}F(t)-E_m(t)A_m^{-1}F(0)
       -\int_0^tE_m(t-r)A_m^{-1}F'(r)\dd r.
\end{equation}
The semigroup bound, together with $u_m'=c_m(F-A_mu_m)$, yields
the general emission estimate
\begin{equation}\label{eq:general-source-bound}
 \|u_m\|_{C([0,T];\DD(A_m))}
 +\|u_m'\|_{C([0,T];L^2(\Om))}
 \le C_T\|F\|_{C^1([0,T];L^2(\Om))}.
\end{equation}
Taking $F=S_g$ and applying~\eqref{eq:tracebound} proves
\eqref{eq:general-input-bound}. Uniqueness, linearity, and causality
follow successively for $u_e$, the $z_k$, and $u_m$. Since the
coefficients are independent of time and the initial data vanish,
uniqueness also shows that delaying $g$ delays the response by the
same amount, provided the input extended by zero before onset is
still $C^1$ in time. The assertions about $u_e$ follow from
Proposition~\ref{prop:general-heat}.
\end{proof}

Taking the Laplace transform separates the memory kernel from the
two diffusion operators.
\begin{corollary}\label{cor:general-transform}
Under the coefficient hypotheses of Proposition~\ref{prop:general-input},
let $g\in C^1([0,\infty);H^{1/2}(\partial\Om))$ satisfy
\[
 \|g(t)\|_{H^{1/2}(\partial\Om)}+\|g'(t)\|_{H^{1/2}(\partial\Om)}\le C e^{\omega t}
 \quad(t\ge0)
\]
for some real $\omega$. For every $s>\max\{\omega,0\}$, we have
\begin{equation}\label{eq:general-transform}
\begin{cases}
 \begin{aligned}
 \widehat u_e(s)&=P_e(s)\widehat g(s),\\
 \widehat z_k(s)&=(s+\lambda_k)^{-1}\widehat u_e(s),\\
 \widehat{M^\theta[g]}(s)
 &=\tr R_m(s)\bigl(r_\theta(\cdot,s) \widehat u_e(s)\bigr),
 \end{aligned}
\end{cases}
\end{equation}
where $r_\theta$ is the Laplace transform of $\mathcal K$ in time,
\begin{equation}\label{eq:rational}
 r_\theta(x,s)=\sum_{k=1}^K\frac{p_k(x)}{s+\lambda_k(x)},
 \qquad s>0.
\end{equation}

\end{corollary}
\begin{proof}
Set $v=P_e(0)g$. The excitation formula is
\[
 u_e(t)=v(t)-E_e(t)v(0)-\int_0^tE_e(t-r)v'(r)\dd r.
\]
Set $\eta=\max\{\omega,0\}$. By~\eqref{eq:semigroupbound} and
\eqref{eq:z-source}, the $L^2(\Om)$ norms of $u_e$, $z_k$, $z_k'$,
$S_g$, and $S_g'$ are bounded by $C(1+t)^j e^{\eta t}$ for some
integer $j$. By~\eqref{eq:variable-graph} and
$u_m'=c_m(S_g-A_mu_m)$, the same holds, possibly with larger $j$,
for $\|u_m\|_{\DD(A_m)}$ and $\|u_m'\|_{L^2(\Om)}$.
Thus all integrals below converge absolutely for $s>\eta$.
Substituting $\widehat{v'}=s\widehat v-v(0)$ cancels the terms
involving $v(0)$ and gives
\[
 \widehat u_e(s)
 =P_e(0)\widehat g(s)-s(s+c_eA_e)^{-1}P_e(0)\widehat g(s)
 =P_e(s)\widehat g(s).
\]
The last step uses~\eqref{eq:shift-lifting}. Transforming the
memory equations gives the second identity and hence
$\widehat u_m(s)=R_m(s)\bigl(r_\theta(\cdot,s)\widehat u_e(s)\bigr)$
by the emission equation. Graph-norm integrability and
\eqref{eq:tracebound} allow the trace to pass through the integral.
\end{proof}

For a spatial profile $\varphi$ and a temporal profile $a$, write
$M_{\varphi,a}^\theta:=M^\theta[\varphi a]$.
We first use $h(t)=e^{-\rho t}$, $t\ge0$, with $\rho>0$.
The resulting emission flux is real-analytic in positive time, a
property that permits us to use finite-time data.

\begin{corollary}\label{lem:variable-forward}
Let $\varphi\in H^{1/2}(\partial\Om)$ and $g=\varphi h$.
Suppose that $p_k\in L^\infty(\Om)$ and the measurable decay rates
satisfy $0<\lambda_*\le\lambda_k\le\beta<\infty$ almost everywhere
in $\Om$. Then $M_{\varphi,h}^\theta$ is real-analytic
on $(0,\infty)$ with values in $L^2(\partial\Om)$. For every $s>0$,
\begin{equation}\label{eq:variable-transform}
 \widehat u_e(s)=\frac{P_e(s)\varphi}{s+\rho},\qquad
 \widehat M_{\varphi,h}^\theta(s)=\frac1{s+\rho}
       \tr R_m(s)\bigl(r_\theta(\cdot,s)P_e(s)\varphi\bigr).
\end{equation}
Consequently, equality of two such observations almost everywhere
on any nonempty open subset $I\subseteq(0,T)$ implies equality of
their auxiliary extensions for all $t>0$.
\end{corollary}
\begin{proof}
Set $v=P_e(0)\varphi$. Substituting this input into the general
lifting formula~\eqref{eq:general-lifting} gives
\begin{equation}\label{eq:heat-lifting}
 u_e(t)=h(t)v+w(t),\qquad
 w(t)=-E_e(t)v+\rho\int_0^tE_e(t-r)h(r)v\dd r.
\end{equation}
The initial and boundary data may be incompatible at $t=0$.
We use $H^2(\Om)$ regularity of $u_e$ only for $t>0$.

To prove analyticity, put $b(t)=h(t)v$ and
$X=(w,b,z_1,\ldots,z_K,u_m)\in\mathcal H:=(L^2(\Om))^{K+3}$.
The resulting autonomous system has generator
\begin{equation}\label{eq:block-generator}
 \mathcal G_\theta X=
 \begin{pmatrix}
 -c_eA_ew+\rho b\\
 -\rho b\\
 (w+b-\lambda_kz_k)_{k=1}^K\\
 -c_mA_mu_m+c_m\sum_kp_kz_k
 \end{pmatrix},
\end{equation}
with domain $\DD(A_e)\times \bigl(L^2(\Om)\bigr)^{K+1}\times\DD(A_m)$ and
initial state $(-v,v,0,\ldots,0)$.
The diagonal part $\mathcal A_0$ of $\mathcal G_\theta$ generates
an analytic semigroup, since the heat semigroups are analytic and
the remaining diagonal blocks are bounded. The off-diagonal part
$\mathcal B_\theta$ is bounded on $\mathcal H$ because $K$ is finite
and $p_k\in L^\infty(\Om)$. The bounded perturbation
theorem~\cite[Chapter~3, Corollary~2.2]{Pazy} therefore gives
analyticity of the semigroup generated by $\mathcal G_\theta$.

For $t>0$, $(X(t),X'(t))$ is analytic with values in the closed
graph of $\mathcal G_\theta$. Its graph norm is equivalent to that
of $\mathcal A_0$ by boundedness of $\mathcal B_\theta$.
Thus $u_m$ is analytic in $\DD(A_m)$, and~\eqref{eq:tracebound}
gives analyticity of the emission flux in $L^2(\partial\Om)$.
Continuity extends almost everywhere equality on $I$ to all of $I$.
Pairing with arbitrary elements of $L^2(\partial\Om)$ and applying
the identity theorem extends it to $(0,\infty)$.

The identities in~\eqref{eq:variable-transform} follow directly
from Corollary~\ref{cor:general-transform}, since
$\widehat g(s)=\varphi/(s+\rho)$ and one can take $\omega=-\rho$.
For later use, set $a=\min\{\rho,c_e\mu_e,c_m\mu_m,\lambda_*\}>0$.
Convolution with $e^{-at}$ takes $(1+t)^j e^{-at}$ to
$e^{-at}((1+t)^{j+1}-1)/(j+1)$ for $j\ge0$. Applying this bound
successively in~\eqref{eq:heat-lifting}, \eqref{eq:z-source}, and
\eqref{eq:variable-graph}, with $z_k'=u_e-\lambda_kz_k$ and $F=S_g$,
yields
\[
 \begin{aligned}
 \|u_e(t)\|_{L^2(\Om)}&\le C(1+t)e^{-at}\|v\|_{L^2(\Om)},\\
 \|z_k(t)\|_{L^2(\Om)}+\|z_k'(t)\|_{L^2(\Om)}
   &\le C(1+t)^2e^{-at}\|v\|_{L^2(\Om)},\\
 \|u_m(t)\|_{\DD(A_m)}+\|u_m'(t)\|_{L^2(\Om)}
   &\le C(1+t)^3e^{-at}\|v\|_{L^2(\Om)}.
 \end{aligned}
\]
The last estimate also uses $u_m'=c_m(S_g-A_mu_m)$.
It guarantees integrability of the emission flux on $(0,\infty)$.
\end{proof}
\Needspace{16\baselineskip}
\section{Recovery of fluorescence lifetime mixtures}\label{sec:uniqueness}

\subsection{Uniqueness from a full family of illuminations}
Throughout this section the optical coefficients are known and may
differ between wavelengths. We first vary the spatial profile
$\varphi$ while keeping $h(t)=e^{-\rho t}$ fixed, with $\rho>0$.
\begin{assumption}\label{ass:full-spatial}
Illumination and observation take place on the entire boundary
$\partial\Om$. A mixture $\theta$ as in Problem~\ref{prob:inverse}
is admissible if the following conditions hold.
\begin{enumerate}[label=(\roman*)]
 \item The number of components $K\ge1$ is finite.
 \item Each $p_k\in C(\overline\Om)$ is nonnegative, and
       $\{x\in\Om:p_k(x)>0\}$ is dense in $\Om$.
 \item The rates $\lambda_k\in C(\overline\Om)$ satisfy
       $0<\lambda_1\le\cdots\le\lambda_K$ on $\overline\Om$.
       For every $i<j$, the set $\{x\in\Om:\lambda_i(x)=\lambda_j(x)\}$
       has empty interior.
\end{enumerate}
\end{assumption}

\begin{remark}\label{rem:sharp}
The density conditions in
Assumption~\ref{ass:full-spatial}\textup{(ii)--(iii)} are sharp for
recovery of all continuous fields. Even for fixed $K$, a weight
vanishing on an open set can hide changes in its lifetime there,
and coincident rates on an open set can hide a redistribution
of weights.
\end{remark}

\begin{remark}\label{rem:sharp-examples}
Identifying $K$ alone requires less information. Suppose each
candidate has at least one point where all weights are positive
and the rates are pairwise distinct. By~\eqref{eq:rational}, $K$
is then the maximum over $x\in\Om$ of the number of distinct poles
of $r_\theta(x,\cdot)$. The following examples illustrate the
distinction in Remark~\ref{rem:sharp}.

This condition still allows a rate to be undetectable on an open
set. On $\Om=B_1(0)\subset\R^3$, write $a_+=\max\{a,0\}$ and
choose a nonzero $\eta\in C_c^\infty(B_{1/4}(0);\R)$ with
$\|\eta\|_\infty<1/2$. Take $\lambda_1=1$, $\lambda_2=2$,
$p_1=(-x_1-1/2)_+$ and $p_2=1$. Both weights are positive where
$x_1<-1/2$. Yet replacing $\lambda_1$ by $1+\eta$ preserves the
strict ordering and leaves the kernel unchanged because $p_1$
vanishes on the support of $\eta$.

If we take $p_2=(x_1-1/2)_+$ instead, both weights are nontrivial
but their supports are disjoint. Even $K$ is now ambiguous, since
\[
 p_1(x)e^{-t}+p_2(x)e^{-2t}
   =(p_1(x)+p_2(x))e^{-\widetilde\lambda(x)t},
 \qquad
 \widetilde\lambda(x)=\min\{2,\max\{1,3/2+x_1\}\}.
\]
The single rate $\widetilde\lambda$ interpolates between $1$ and
$2$ in the slab where both weights vanish.

Finally, let $\lambda_1=1$ and $\lambda_2=1+(|x|-1/2)_+$ on the
same ball. The two strictly positive weight pairs $(1,1)$ and
$(1+\eta,1-\eta)$ give the same kernel because the rates agree
on the support of $\eta$. In all three examples, equality of the
kernels implies equality of the emission fluxes for every
illumination with fixed optical coefficients.
\end{remark}

\Needspace{9\baselineskip}
To recover the kernel, we use an orthogonality relation for products
of solutions. D\"olz, Egger, and
Schlottbom~\cite[Remark~3.3]{DES2021} derived such a relation for
excitation and adjoint emission fields in an elliptic fluorescence
model. Here the Laplace transform shifts both elliptic operators.
The next lemma establishes completeness of the resulting products.

\begin{lemma}\label{lem:products}
Let the coefficients satisfy~\eqref{eq:coeff} and let $s>0$.
If $F\in L^\infty(\Om)$ satisfies
\begin{equation}\label{eq:product-orthogonality}
 \int_\Om F(x)v(x)w(x)\dd x=0
\end{equation}
for every pair $v,w\in H^2(\Om)$ solving
$(\mathcal L_e+s/c_e)v=0$ and $(\mathcal L_m+s/c_m)w=0$,
respectively, then $F=0$ almost everywhere in $\Om$.
The pairing in~\eqref{eq:product-orthogonality} is bilinear.
\end{lemma}
\begin{proof}
We first reduce each shifted diffusion equation to a conductivity
equation. Suppress the wavelength index, write $V_s=q+s/c$, and
let $b_s$ be the unique weak solution of
\begin{equation}\label{eq:positive-solution}
 -\nabla\cdot(D\nabla b_s)+V_s b_s=0\quad\text{in }\Om,\qquad
 b_s=1\quad\text{on }\partial\Om .
\end{equation}
Coercivity gives existence and uniqueness for $b_s-1\in H_0^1(\Om)$.
Since $D^{-1}\in W^{1,\infty}(\Om)$, we may test the weak equation
with $\phi/D$ for $\phi\in H_0^1(\Om)$. This gives
\[
 -\Delta(b_s-1)=D^{-1}(\nabla D\cdot\nabla b_s-V_s b_s)
       \in L^2(\Om).
\]
Dirichlet solvability for the Laplacian~\cite[Theorem~9.15]{GT}
with $p=2$ and weak uniqueness give $b_s-1\in H^2(\Om)$.
In dimension three, $H^2(\Om)\hookrightarrow W^{1,6}(\Om)$, so
the right-hand side belongs to $L^6(\Om)$. Applying the same
argument with $p=6$ yields
$b_s\in W^{2,6}(\Om)\subset W^{1,\infty}(\Om)$.
The weak maximum principle gives $0\le b_s\le1$.
Since $b_s$ has trace one, the interior Harnack
inequality~\cite[Theorem~8.20]{GT} implies $b_s>0$ in $\Om$.
Continuity up to the boundary then gives $\min_{\overline\Om}b_s>0$.
Consequently $\gamma_s:=Db_s^2$ is a uniformly positive Lipschitz
conductivity. The product rule and~\eqref{eq:positive-solution}
give, in the weak sense,
\begin{equation}\label{eq:positive-transform}
 (\mathcal L+s/c)(b_s w)
     =-b_s^{-1}\nabla\cdot(\gamma_s\nabla w).
\end{equation}
Both $b_s$ and $b_s^{-1}$ belong to $W^{2,6}(\Om)$, so multiplication
by either preserves $H^2(\Om)$.

We use the complex geometrical optics (CGO) method of Sylvester
and Uhlmann~\cite{SU} with the construction of Caro and
Rogers~\cite{CR} for Lipschitz conductivities.
Write $\gamma=\gamma_s$ and choose a ball $B$ containing
$\overline\Om$. Extend $\log\gamma$ to a Lipschitz function on
$\R^3$, multiply by a smooth compactly supported cutoff equal to
one near $\overline\Om$, and exponentiate. This gives a uniformly
positive Lipschitz extension of $\gamma$. Choose $R_0>1$ so that
$\overline B\subset B_{R_0}(0)$ and $\gamma=1$ outside $B_{R_0}(0)$.
Then
\[
 Q=\tfrac12\Delta\log\gamma+\tfrac14|\nabla\log\gamma|^2
    \in H^{-1}(\R^3)
\]
is compactly supported. For $U\in H^1(B)$ and $\phi\in C_c^\infty(B)$,
set
\[
 \mathfrak q_\gamma(U,\phi):=\langle Q,U\phi\rangle
 =-\tfrac12\int_B\nabla\log\gamma\cdot\nabla(U\phi)\dd x
  +\tfrac14\int_B|\nabla\log\gamma|^2U\phi\dd x .
\]
Since $\nabla\log\gamma\in L^\infty(B)$, the Cauchy--Schwarz
inequality bounds the right-hand side by
$C_\gamma\|U\|_{H^1(B)}\|\phi\|_{H^1(B)}$ in absolute value.
Thus $\mathfrak q_\gamma$ extends by density to a continuous bilinear
form on $H^1(B)\times H_0^1(B)$. Expanding the gradients gives
\[
 \int_B\gamma\nabla(\gamma^{-1/2}U)\cdot\nabla(\gamma^{-1/2}\phi)\dd x
 =\int_B\nabla U\cdot\nabla\phi\dd x+\mathfrak q_\gamma(U,\phi).
\]
Multiplication by $\gamma^{\pm1/2}$ preserves $H_0^1(B)$.
Hence $(-\Delta+Q)U=0$ in $B$ if and only if
$w=\gamma^{-1/2}U$ solves $\nabla\cdot(\gamma\nabla w)=0$ there.

For $\zeta\in\C^3\setminus\{0\}$ with $\zeta\cdot\zeta=0$, set
$R=|\zeta|$ and define
\[
 m_\zeta(\eta)=R+\bigl|\,|\eta|^2+2\mathrm i\zeta\cdot\eta\,\bigr|,
 \qquad
 \|u\|_{X_\zeta^b}^2
 =\int_{\R^3}m_\zeta(\eta)^{2b}|(\mathcal F u)(\eta)|^2\dd\eta,
\]
where $\mathcal F$ is the unitary Fourier transform with phase
$e^{\mathrm i x\cdot\eta}$. We use the restriction norm on $X_\zeta^b(B)$.
Fix $A>\max\{1,\|\nabla\log\gamma\|_{L^\infty(\R^3)}\}$ independently
of $\zeta$. The null condition gives
$|\operatorname{Re}\zeta|=|\operatorname{Im}\zeta|=R/\sqrt2$
and $\operatorname{Re}\zeta\cdot\operatorname{Im}\zeta=0$.
For $R/\sqrt2>C_0R_0^3A^4$, Caro and
Rogers~\cite[Proposition~2.5]{CR} therefore give a solution of
$(-\Delta+Q)U_\zeta=0$ in $B$ of the form
\[
 U_\zeta=e^{\zeta\cdot x}(1+\psi_\zeta),\qquad
 \|\psi_\zeta\|_{X_\zeta^{1/2}(B)}
      \le C\|Q\|_{X_\zeta^{-1/2}} .
\]
Here $C$ is independent of $\zeta$. For fixed $\zeta\ne0$ the
weight $m_\zeta$ is comparable to
$1+|\eta|^2$ with constants depending on $\zeta$, so
$U_\zeta\in H^1(B)$.

Only an $L^2$ estimate on the remainder is needed here. Since
$m_\zeta\ge R$, taking the infimum over extensions gives
\begin{equation}\label{eq:cgo-L2}
 \|\psi_\zeta\|_{L^2(B)}^2
 \le \frac{C}{R}\|Q\|_{X_\zeta^{-1/2}}^2
 = C\int_{\R^3}\frac{|(\mathcal F Q)(\eta)|^2}
                         {R\,m_\zeta(\eta)}\dd\eta
 \longrightarrow0\qquad(R\to\infty).
\end{equation}
Indeed, for $R\ge1$ we have $R\,m_\zeta(\eta)\ge R^2$ when
$|\eta|\le4R$, while $m_\zeta(\eta)\ge|\eta|^2/2$ when
$|\eta|>4R$. Hence the integrand is dominated by
$C|(\mathcal F Q)(\eta)|^2/(1+|\eta|^2)$, which is integrable.
Pointwise convergence to zero gives~\eqref{eq:cgo-L2}.

The function $w_\zeta=\gamma^{-1/2}U_\zeta$ satisfies
$-\Delta w_\zeta=\nabla\log\gamma\cdot\nabla w_\zeta\in L^2(B)$.
Since $\overline\Om\subset B$, interior regularity gives
$w_\zeta|_\Om\in H^2(\Om)$. Multiplication by $b_s$ thus yields
an $H^2(\Om)$ solution of the shifted equation by~\eqref{eq:positive-transform},
\[
 b_s w_\zeta=D^{-1/2}e^{\zeta\cdot x}(1+\psi_\zeta)
 \quad\text{in }\Om .
\]

Apply this construction independently at the two wavelengths.
Given $\xi\in\R^3$, take orthonormal $e_1,e_2$ perpendicular
to $\xi$. For $\kappa>|\xi|/2$ put $r_\kappa=(\kappa^2-|\xi|^2/4)^{1/2}$
and choose
\[
 \zeta_e=\kappa e_1+\mathrm i(\xi/2+r_\kappa e_2),\qquad
 \zeta_m=-\kappa e_1+\mathrm i(\xi/2-r_\kappa e_2).
\]
Both phases are null and $\zeta_e+\zeta_m=\mathrm i\xi$.
Writing $\psi_e,\psi_m$ for the corresponding remainders,
we obtain from~\eqref{eq:product-orthogonality}
\[
 0=\int_\Om \frac{F(x)}{\sqrt{D_e(x)D_m(x)}}e^{\mathrm i\xi\cdot x}
                 (1+\psi_e)(1+\psi_m)\dd x.
\]
By~\eqref{eq:cgo-L2}, both remainders tend to zero in $L^2(\Om)$
as $\kappa\to\infty$, so their product tends to zero in $L^1(\Om)$.
Since $F/\sqrt{D_eD_m}$ is bounded, passage to the limit shows that
the Fourier transform of its zero extension vanishes at every
$\xi\in\R^3$. Fourier injectivity gives $F=0$ almost everywhere.
\end{proof}

We next determine the mixture from the Laplace transform of its
memory kernel.

\begin{lemma}\label{lem:rational-identification}
Let $\theta$ and $\widetilde\theta$ satisfy
Assumption~\ref{ass:full-spatial}. If
\[
 r_\theta(x,s)=r_{\widetilde\theta}(x,s),
 \qquad x\in\overline\Om,\quad s>0,
\]
where $r_\theta$ is defined in~\eqref{eq:rational}, then
$K=\widetilde K$ and, for every $1\le k\le K$,
\[
 p_k=\widetilde p_k,\qquad
 \lambda_k=\widetilde\lambda_k,\qquad
 \tau_k=\widetilde\tau_k
 \quad\text{on }\overline\Om.
\]
\end{lemma}
\begin{proof}
For each mixture, consider the set on which all weights are
positive and the decay rates are pairwise distinct,
\begin{equation}\label{eq:common-regular-set}
 G_\theta=\{x\in\Om:p_k(x)>0\ \text{for all }k,\
                    \lambda_i(x)<\lambda_j(x)\ \text{for all }i<j\}.
\end{equation}
By continuity and Assumption~\ref{ass:full-spatial}\textup{(ii)--(iii)},
$G_\theta$ and $G_{\widetilde\theta}$ are finite intersections of
open dense sets. Hence $G:=G_\theta\cap G_{\widetilde\theta}$ is
open and dense in $\Om$.

Fix $x\in G$. Clearing denominators shows that equality for $s>0$
implies equality as rational functions of $z\in\C$.
The $K$ poles of $r_\theta(x,\cdot)$ are distinct and simple, with
\[
 \lim_{z\to-\lambda_k(x)}(z+\lambda_k(x))r_\theta(x,z)
     =p_k(x)>0,\qquad 1\le k\le K.
\]
The same argument applies to $r_{\widetilde\theta}(x,\cdot)$.
Matching the poles in order gives $K=\widetilde K$ and
$\lambda_k(x)=\widetilde\lambda_k(x)$. Matching their residues
gives $p_k(x)=\widetilde p_k(x)$. Since $\overline G=\overline\Om$,
continuity extends these identities to $\overline\Om$.
Taking reciprocals recovers the lifetimes.
\end{proof}

We can now recover the kernel from the emission flux and then
identify its components.

\begin{theorem}\label{thm:full-spatial}
Let the optical coefficients at both wavelengths be fixed and
satisfy~\eqref{eq:coeff}. Fix $T>0$ and $\rho>0$, and use the illuminations
$g(x,t)=\varphi(x)e^{-\rho t}$ on $0<t<T$. Let $\theta$ and
$\widetilde\theta$ satisfy Assumption~\ref{ass:full-spatial}, and let
$I\subseteq(0,T)$ be any nonempty open set. If, for every
$\varphi\in C^\infty(\partial\Om;\R)$,
\[
 M_{\varphi,h}^\theta(t)=M_{\varphi,h}^{\widetilde\theta}(t)
 \quad\text{in }L^2(\partial\Om)\text{ for a.e. }t\in I,
\]
then $K=\widetilde K$ and, for each $1\le k\le K$,
$p_k=\widetilde p_k$, $\lambda_k=\widetilde\lambda_k$, and
$\tau_k=\widetilde\tau_k$ on $\overline\Om$.
\end{theorem}

\begin{proof}
The finitely many rates in the two mixtures are continuous and
strictly positive on $\overline\Om$, so they have common positive
lower and finite upper bounds. For each real smooth $\varphi$,
Corollary~\ref{lem:variable-forward} extends equality of the fluxes
to every $t>0$. For $s>0$ set
\[
 F_s:=r_\theta(\cdot,s)-r_{\widetilde\theta}(\cdot,s)
       \in C(\overline\Om).
\]
Taking Laplace transforms in time and cancelling the common factor
$(s+\rho)^{-1}$ in~\eqref{eq:variable-transform} gives
\begin{equation}\label{eq:Rm-Fs}
 \tr R_m(s)\bigl(F_sP_e(s)\varphi\bigr)=0,
 \qquad s>0,\quad \varphi\in C^\infty(\partial\Om;\R).
\end{equation}
For fixed $s$, the map on the left is bounded from
$H^{1/2}(\partial\Om)$ to $L^2(\partial\Om)$ by
Lemma~\ref{lem:regular-excitation}, boundedness of $F_s$,
the resolvent bound $R_m(s):L^2(\Om)\to\DD(A_m)$, and
\eqref{eq:tracebound}. Complex linearity and density therefore
extend~\eqref{eq:Rm-Fs} to every $\varphi\in H^{1/2}(\partial\Om)$.

Take any solution pair $v,w$ as in Lemma~\ref{lem:products}.
The Lipschitz trace of $D_e$ gives $\varphi:=B_ev\in H^{1/2}(\partial\Om)$,
so uniqueness implies $P_e(s)\varphi=v$. Thus
$U_s:=R_m(s)(F_sv)\in\DD(A_m)$ has zero trace by~\eqref{eq:Rm-Fs}.
Its homogeneous Robin condition also gives $D_m\partial_\nu U_s=0$.
Since $D_m\nabla U_s,D_m\nabla w\in H^1(\Om)^3$, the bilinear
Green identity yields
\begin{equation}\label{eq:full-integral}
 \int_\Om F_s v w\dd x
 =\int_{\partial\Om}D_m
       \bigl(U_s\partial_\nu w-w\partial_\nu U_s\bigr)\dd\sigma=0.
\end{equation}
Lemma~\ref{lem:products} now gives $F_s=0$ almost everywhere
in $\Om$, hence everywhere on $\overline\Om$ by continuity.
As $s>0$ was arbitrary, we have
\begin{equation}\label{r1=r2}
 r_\theta(x,s)=r_{\widetilde\theta}(x,s),
 \qquad x\in\overline\Om,\quad s>0.
\end{equation}
Lemma~\ref{lem:rational-identification} applied to~\eqref{r1=r2}
proves the theorem.
\end{proof}

\subsection{Uniqueness from a single encoded illumination}\label{sec:encoding}

Theorem~\ref{thm:full-spatial} allows any nonempty open observation
window for a full family of illuminations. For a single encoded
illumination we use the flux on $(0,T)$. Each new spatial profile
must be distinguished from the responses to all earlier profiles,
which persist through the memory term.

\Needspace{6\baselineskip}
Following the successive activation of spatial profiles used by
Kian, Li, Liu, and Yamamoto~\cite{KLLY2021} for fractional diffusion
with Dirichlet data, we use translates of a common temporal profile.
For the Robin system with memory we choose
\begin{equation}\label{eq:filtered-profile}
 f(t)=
 \begin{cases}
  t^3e^{-\rho t}/6,&t>0,\\
  0,&t\le0,
 \end{cases}
 \qquad  \widehat f(s)=(s+\rho)^{-4}\quad(s>0).
\end{equation}
The function $f$ and its first two derivatives vanish at zero, so
delayed copies of $f$ are $C^2$ across their activation times.
The next lemma shows how to recover the response to $h$ from the
response to $f$. Here $*$ denotes causal convolution,
$(a*v)(t)=\int_0^t a(t-r)v(r)\dd r$.

\begin{lemma}\label{lem:filtered-response}
Let $\theta$ satisfy Assumption~\ref{ass:full-spatial} and let
$f$ be given by~\eqref{eq:filtered-profile}. For every
$\varphi\in C^\infty(\partial\Om;\R)$, the emission flux
$M_{\varphi,f}^\theta$ is real-analytic on $(0,\infty)$ with values
in $L^2(\partial\Om)$ and satisfies
\begin{equation}\label{eq:filter-recovery}
 M_{\varphi,f}^\theta=h*h*h*M_{\varphi,h}^\theta,\qquad
 (\partial_t+\rho)^3M_{\varphi,f}^\theta=M_{\varphi,h}^\theta
 \quad(t>0).
\end{equation}
Moreover,
\begin{equation}\label{eq:filtered-transform}
 \widehat M_{\varphi,f}^\theta(s)=
 \frac1{(s+\rho)^4}\tr R_m(s)
       \bigl(r_\theta(\cdot,s)P_e(s)\varphi\bigr),\qquad s>0.
\end{equation}
\end{lemma}
\begin{proof}
Set $V_0=M_{\varphi,h}^\theta$ and $V_j=h*V_{j-1}$ for $j=1,2,3$.
The decay bound in the proof of Corollary~\ref{lem:variable-forward}
and~\eqref{eq:tracebound} imply $V_0\in L^1(0,\infty;L^2(\partial\Om))$.
Since $h\in L^1(0,\infty)$, Fubini's theorem gives
$\widehat V_j(s)=(s+\rho)^{-j}\widehat V_0(s)$ for $s>0$.

As $f$ and $f'$ are bounded, Corollary~\ref{cor:general-transform}
with $\omega=0$ yields~\eqref{eq:filtered-transform}.
Comparison with~\eqref{eq:variable-transform} gives
\[
 \widehat M_{\varphi,f}^{\theta}(s)
 =(s+\rho)^{-3}\widehat M_{\varphi,h}^{\theta}(s)
 =\widehat V_3(s),\qquad s>0.
\]
Both responses are continuous and their Laplace integrals converge
absolutely for $s>0$. Pairing with arbitrary elements of
$L^2(\partial\Om)$ and using uniqueness of the scalar Laplace
transform gives $M_{\varphi,f}^\theta=V_3$ on $[0,\infty)$.

By Corollary~\ref{lem:variable-forward}, $V_0$ is analytic on
$(0,\infty)$. For $j=1,2,3$ we have
$(e^{\rho t}V_j)'=e^{\rho t}V_{j-1}$. Integrating the local
$L^2(\partial\Om)$-valued power series on the right term by term
proves analyticity of $V_j$ by induction. The same identities give
$(\partial_t+\rho)^3V_3=V_0$, proving~\eqref{eq:filter-recovery}.
\end{proof}

We now separate the responses to the individual spatial profiles.
\Needspace{12\baselineskip}
\begin{lemma}\label{lem:encoded-separation}
Fix $T>0$ and let $f$ be given by~\eqref{eq:filtered-profile}.
Choose spatial profiles $\varphi_j\in C^\infty(\partial\Om;\R)$,
amplitudes $a_j>0$, and activation times
$0=t_1<t_2<\cdots\uparrow T_*<T$ such that
$\sum_{j=1}^\infty a_j\|\varphi_j\|_{C^2(\partial\Om)}<\infty$.
Define the encoded illumination by
\begin{equation}\label{eq:encoded-input}
 g(x,t)=\sum_{j=1}^\infty a_j\varphi_j(x)f(t-t_j).
\end{equation}
Then $g\in C^2([0,T];C^2(\partial\Om))$ and $g(0)=0$.
For any two mixtures satisfying Assumption~\ref{ass:full-spatial},
\[
 M^\theta[g](t)=M^{\widetilde\theta}[g](t)
 \quad\text{in }L^2(\partial\Om)\text{ for a.e. }t\in(0,T)
\]
implies
\begin{equation}\label{eq:separated-responses}
 M_{\varphi_j,f}^{\theta}(t)=M_{\varphi_j,f}^{\widetilde\theta}(t),\quad M_{\varphi_j,h}^{\theta}(t)=M_{\varphi_j,h}^{\widetilde\theta}(t),
 \quad t>0,\quad j\ge1.
\end{equation}
\end{lemma}

\begin{proof}
Since $f,f',f''$ are bounded on $\R$, the summability assumption
gives uniform convergence of~\eqref{eq:encoded-input} and its first
two time derivatives in $C^2(\partial\Om)$, including at $T_*$.
Thus the partial sums $g_J$ converge to $g$ in
$C^2([0,T];C^2(\partial\Om))$, and $g(0)=0$. In particular, they
converge in $C^1([0,T];H^{1/2}(\partial\Om))$. By
\eqref{eq:general-input-bound}, $M^\theta[g_J]\to M^\theta[g]$
in $C([0,T];L^2(\partial\Om))$.

For each partial sum, linearity and invariance under time delays
give a sum of delayed responses, each extended by zero before
activation. Passing to the limit gives
\begin{equation}\label{eq:encoded-superposition}
 M^\theta[g](t)=
 \sum_{j:t_j<t}a_jM_{\varphi_j,f}^{\theta}(t-t_j),
 \qquad 0\le t\le T.
\end{equation}
Only finitely many terms contribute at each $t<T_*$. Uniform
convergence justifies the formula also for $t\ge T_*$.

Fix $n\ge1$ and suppose that
\[
 M_{\varphi_j,f}^{\theta}(t)
 =M_{\varphi_j,f}^{\widetilde\theta}(t)
 \quad\text{for all }t>0\text{ and }1\le j<n.
\]
For $n=1$ this hypothesis is empty. On $(t_n,t_{n+1})$ only the
first $n$ profiles are active. Subtracting~\eqref{eq:encoded-superposition}
for the two mixtures and cancelling the first $n-1$ responses gives
\[
 a_n\bigl(M_{\varphi_n,f}^{\theta}(t-t_n)
          -M_{\varphi_n,f}^{\widetilde\theta}(t-t_n)\bigr)=0
 \quad\text{for a.e. }t\in(t_n,t_{n+1}).
\]
Since $a_n>0$, the responses agree almost everywhere on
$(0,t_{n+1}-t_n)$. By Lemma~\ref{lem:filtered-response} and the
analytic continuation argument in Corollary~\ref{lem:variable-forward},
\[
 M_{\varphi_n,f}^{\theta}(t)
 =M_{\varphi_n,f}^{\widetilde\theta}(t)
 \quad\text{for every }t>0.
\]
Every interval $(t_n,t_{n+1})$ has positive length, so induction
gives this equality for all $n$. Applying $(\partial_t+\rho)^3$
and using~\eqref{eq:filter-recovery} proves~\eqref{eq:separated-responses}.
\end{proof}

Analytic continuation is applied to each isolated response in its
own time variable. No analyticity of the combined flux at the
accumulation time $T_*$ is needed.

\Needspace{9\baselineskip}
Choosing nonnegative profiles with dense linear span yields
uniqueness from a single encoded illumination.

\begin{theorem}\label{thm:single-full}
Fix the optical coefficients satisfying~\eqref{eq:coeff} and let
$T,\rho>0$. Use the encoded illumination~\eqref{eq:encoded-input}
with $f$ as in~\eqref{eq:filtered-profile}. Suppose the nonnegative
profiles $\varphi_j\in C^\infty(\partial\Om;\R)$ have dense real
linear span in $H^{1/2}(\partial\Om;\R)$ and the activation times
and amplitudes satisfy
\[
 0=t_1<t_2<\cdots\uparrow T_*<T,\qquad
 a_j>0,\qquad
 \sum_{j=1}^{\infty}a_j\|\varphi_j\|_{C^2(\partial\Om)}<\infty.
\]
All these choices are fixed independently of the unknown parameters.
Let the mixtures $\theta$ and $\widetilde\theta$ satisfy
Assumption~\ref{ass:full-spatial}. If
\begin{equation}\label{eq:single-equality}
 M^\theta[g]=M^{\widetilde\theta}[g]
 \quad\text{in }L^2(\partial\Om\times(0,T)),
\end{equation}
then $K=\widetilde K$ and, for $1\le k\le K$,
\[
 p_k=\widetilde p_k,\qquad \lambda_k=\widetilde\lambda_k,
 \qquad \tau_k=\widetilde\tau_k\quad\text{on }\overline\Om.
\]
\end{theorem}

\begin{proof}
We first verify that such an illumination can be chosen independently
of the unknowns. By separability and smooth density, choose a sequence
of real smooth functions $(\psi_j)$ dense in
$H^{1/2}(\partial\Om;\R)$. Enumerate the constant function $1$
and the functions $\psi_j+C_j$, where
$C_j=\|\psi_j\|_{L^\infty(\partial\Om)}$, as $(\varphi_j)$.
These profiles are nonnegative, and their real span contains every
$\psi_j$. For any $T_*\in(0,T)$, one may take
\begin{equation}\label{eq:countable-design}
 t_j=T_*(1-2^{1-j}),\qquad
 a_j=\frac{2^{-j}}{1+\|\varphi_j\|_{C^2(\partial\Om)}},
 \qquad j\ge1.
\end{equation}
Then $t_{j+1}-t_j=T_*2^{-j}$ and
$\sum_j a_j\|\varphi_j\|_{C^2(\partial\Om)}\le1$.

For any admissible design, $g\ge0$ term by term.
Lemma~\ref{lem:encoded-separation} gives
$g\in C^2([0,T];C^2(\partial\Om))$ and $g(0)=0$.
By Fubini's theorem,~\eqref{eq:single-equality} gives equality of
the fluxes in $L^2(\partial\Om)$ for almost every $t\in(0,T)$.
The same lemma therefore yields
\[
 M_{\varphi_j,h}^{\theta}(t)
 =M_{\varphi_j,h}^{\widetilde\theta}(t),
 \qquad t>0,\quad j\ge1,
 \qquad h(t)=e^{-\rho t}.
\]
Linearity extends this equality to the real span of the profiles.
Signed coefficients are used only to combine responses after the
measurement. For either mixture,~\eqref{eq:general-input-bound} gives
\[
 \|M_{\varphi,h}^\theta\|_{C([0,T];L^2(\partial\Om))}
 \le C_{\theta,T}\|h\|_{C^1([0,T])}
                \|\varphi\|_{H^{1/2}(\partial\Om)}.
\]
By density the two fluxes therefore agree on $[0,T]$ for every
real smooth profile. Theorem~\ref{thm:full-spatial} with $I=(0,T)$
proves the claim.
\end{proof}

\section[Joint recovery of optical coefficients and fluorescence lifetime mixtures]{Joint recovery of optical coefficients and fluorescence lifetime mixtures}\label{sec:joint-background}

We turn to Problem~\ref{prob:joint-background}. The excitation flux
determines $(D_e,q_e)$, as we prove below. To apply
Theorem~\ref{thm:single-full} to the emission flux, we also need
$(D_m,q_m)$. We first describe a calibration under which the former
pair determines the latter.

Both wavelengths probe the same medium. In a dilute optical phantom,
for example, India ink controls absorption and Intralipid controls
reduced scattering~\cite[Eq.~(1)]{Spinelli2014}. Neglecting cross
contributions within the linear calibration range gives
\[
 q_\ell=q_\ell^0+\varepsilon_\ell w_a,\qquad
 \sigma_\ell=\sigma_\ell^0+\kappa_\ell w_s,\qquad \ell\in\{e,m\},
\]
where $q_\ell^0$ and $\sigma_\ell^0$ are the background absorption and
reduced scattering coefficients. The concentrations $w_a$ and $w_s$
are common to both wavelengths, while the slopes $\varepsilon_\ell$
and $\kappa_\ell$ depend on the wavelength. As in the fully
reduced model of Egger, Freiberger, and Schlottbom~\cite{EFS},
we neglect the contribution of dilute fluorophores to the
diffusion and absorption coefficients.

More generally, each of $n$ constituents may affect both absorption
and reduced scattering. Adding their contributions gives the first
relation in~\eqref{eq:calibrated-spectra}, where column $j$ of
$\mathsf S_\ell$ records the response per unit concentration of
constituent $j$. The second relation covers both
$D_\ell=[3(\sigma_\ell+q_\ell)]^{-1}$ for $\alpha=1$~\cite{LinFT2010}
and $D_\ell=(3\sigma_\ell)^{-1}$ for $\alpha=0$~\cite{Corlu2005,Yamada2019}.
The condition on the kernels of the two matrices ensures that
concentration changes invisible at excitation are also invisible
at emission.

\begin{assumption}\label{ass:joint-background}
Let $\theta$ satisfy Assumption~\ref{ass:full-spatial}, let the optical
coefficients satisfy~\eqref{eq:coeff}, and choose the nonnegative
encoded illumination $g$ as in Theorem~\ref{thm:single-full}.

The known calibration consists of an integer $n\ge1$, a parameter
$\alpha\in\{0,1\}$, and, for each $\ell\in\{e,m\}$, a background
vector $v_\ell^0\in C(\overline\Om;\R^2)$ and a spectral response
matrix $\mathsf S_\ell\in C(\overline\Om;\R^{2\times n})$.
These data are independent of $\theta$. We assume that both
wavelengths share an unknown concentration field
$\mathbf w\in C(\overline\Om;[0,\infty)^n)$ such that, on $\overline\Om$,
\begin{equation}\label{eq:calibrated-spectra}
 v_\ell:=\begin{pmatrix}q_\ell\\ \sigma_\ell\end{pmatrix}
 =v_\ell^0+\mathsf S_\ell\mathbf w,\qquad
 D_\ell=\frac{1}{3(\sigma_\ell+\alpha q_\ell)},\qquad \ell\in\{e,m\},
\end{equation}
where $\sigma_\ell>0$ is the reduced scattering coefficient.
We further assume that there is a dense set $E\subset\Om$ such that
\begin{equation}\label{eq:spectral-inclusion}
 \ker\mathsf S_e(x)\subseteq\ker\mathsf S_m(x)
 \qquad\text{for every }x\in E .
\end{equation}
\end{assumption}

The number $n$ of bulk constituents places no restriction on the
number $K$ of lifetime components. Under~\eqref{eq:calibrated-spectra}
we use the continuous representatives of $q_\ell$ and $\sigma_\ell$
on $\overline\Om$. The Lipschitz regularity of $D_\ell$ is a separate
requirement in~\eqref{eq:coeff}. Since
$\sigma_\ell=(3D_\ell)^{-1}-\alpha q_\ell$, specifying $v_\ell$
is equivalent to specifying $(D_\ell,q_\ell)$.

In the phantom model above, nonzero excitation slopes make
$\mathsf S_e=\operatorname{diag}(\varepsilon_e,\kappa_e)$ invertible,
so~\eqref{eq:spectral-inclusion} follows.
Measurements on liquid~\cite[Fig.~4]{Hallacoglu2013} and
solid~\cite[Fig.~3(e)--(f)]{Goldfain2022} phantoms support
approximately linear calibration over the tested concentration
ranges. For Intralipid, dependent scattering can introduce
small deviations from linearity~\cite{DiNinni2011}.

A tissue model based on~\cite{Corlu2005,Jacques2013} gives a second
example. Fixing background absorption, oxygen saturation, and the
scattering exponent leaves total hemoglobin concentration and
scattering amplitude as the two unknowns. Nonzero excitation slopes
again imply~\eqref{eq:spectral-inclusion}.

\begin{remark}\label{rem:optical-ambiguity}
The calibration law~\eqref{eq:calibrated-spectra} alone does not
ensure joint uniqueness. Two constituents may have identical
responses at excitation and different absorption responses at
emission. Redistributing them at fixed total concentration then
changes $q_m$ without affecting $D_e$ or $q_e$.
Appendix~\ref{app:optical-ambiguity} constructs such a redistribution
on the shell $1<|x|<\mathrm e$ with $D_m$ fixed. For the known rate
$\lambda_1=1$, a change in the positive weight $p_1$ exactly offsets
the change in $q_m$, leaving both fluxes unchanged for every
admissible illumination. Thus an additional restriction is needed
in general. The inclusion~\eqref{eq:spectral-inclusion} is sufficient.
\end{remark}

To display the dependence on the unknown coefficients, write the
outgoing fluxes for $\Theta$ as
\begin{equation}\label{eq:joint-observations}
\begin{cases}
 M_e^{D_e,q_e}[g]:=-D_e\partial_\nu u_e=\tr u_e-g,\\
 M_m^{\Theta}[g]:=-D_m\partial_\nu u_m=\tr u_m.
\end{cases}
\end{equation}
The last equalities follow from the Robin conditions. For fixed
optical coefficients, $M_m^\Theta[g]$ is precisely $M^\theta[g]$
in~\eqref{measure-g}. The known input and the excitation flux
determine $\tr u_e$ independently of $\theta$.

In the next two lemmas, $(D,q)$ and $(\widetilde D,\widetilde q)$
denote candidate excitation coefficients.
For $s>0$, define the Robin-to-Dirichlet map
\begin{equation}\label{eq:excitation-robin-map}
 \mathcal N_{D,q}(s):H^{1/2}(\partial\Om)\longrightarrow
 H^{3/2}(\partial\Om),\qquad
 \mathcal N_{D,q}(s)\varphi=\tr v,
\end{equation}
where $v=P_e(s)\varphi$ is the solution in
Lemma~\ref{lem:regular-excitation} for the pair $(D,q)$ and speed
$c_e$. The estimate in that lemma and the trace theorem give
boundedness of $\mathcal N_{D,q}(s)$.

\begin{lemma}\label{lem:excitation-encoded-map}
Let $(D,q)$ and $(\widetilde D,\widetilde q)$ satisfy the coefficient
conditions~\eqref{eq:coeff}, with the same fixed propagation
speed $c_e>0$. Let $g$ be the encoded illumination in
Theorem~\ref{thm:single-full}. If
\[
 M_e^{D,q}[g]=M_e^{\widetilde D,\widetilde q}[g]
 \quad\text{in }L^2(\partial\Om\times(0,T)),
\]
then
\begin{equation}\label{eq:equal-robin-maps}
 \mathcal N_{D,q}(s)=\mathcal N_{\widetilde D,\widetilde q}(s)
 \quad\text{for every }s>0.
\end{equation}
\end{lemma}

\begin{proof}
To separate the excitation responses as in
Lemma~\ref{lem:encoded-separation}, we need continuity in the
illumination and analyticity in time for each individual response.
For $g\in C^2([0,T];H^{1/2}(\partial\Om))$ with $g(0)=0$,
set $v(t)=P_e(0)g(t)$ and $w=u_e-v$. Then $w(0)=0$, and
\eqref{eq:general-lifting-graph} with $F_\ast=-v'$ gives
\[
 A_ew(t)=\frac1{c_e}
 \left[-v'(t)+E_e(t)v'(0)
              +\int_0^tE_e(t-r)v''(r)\dd r\right].
\]
The lifting bound, the graph norm estimate, and the trace theorem
therefore imply
\begin{equation}\label{eq:excitation-trace-continuity}
 \|u_e\|_{C([0,T];H^2(\Om))}
 +\|M_e^{D,q}[g]\|_{C([0,T];L^2(\partial\Om))}
 \le C_{D,q,T}\|g\|_{C^2([0,T];H^{1/2}(\partial\Om))}.
\end{equation}
By linearity this estimate also controls differences of responses.

For a single input $\varphi f$, put $v_\varphi=P_e(0)\varphi$ and
$b_j(t)=t^je^{-\rho t}v_\varphi/j!$ for $0\le j\le3$.
Then $v(t)=b_3(t)=f(t)v_\varphi$, and
\[
 b_0'=-\rho b_0,\qquad
 b_j'=b_{j-1}-\rho b_j\ (1\le j\le3),\qquad
 w'=-c_eA_ew-b_2+\rho b_3.
\]
The initial state is $(w,b_0,b_1,b_2,b_3)(0)=(0,v_\varphi,0,0,0)$.
On $L^2(\Om)^5$ the diagonal generator has blocks $-c_eA_e$
and four copies of $-\rho I$, with domain
$\DD(A_e)\times L^2(\Om)^4$. Its off-diagonal perturbation is bounded,
so the full operator generates an analytic
semigroup~\cite[Chapter~3, Corollary~2.2]{Pazy}. The graph norm
argument in Corollary~\ref{lem:variable-forward} gives analyticity of
$w$ in $\DD(A_e)$ for $t>0$. Since $b_3$ is analytic in $H^2(\Om)$,
so is $u_e=w+b_3$. Taking the trace and subtracting $\varphi f$
gives real-analyticity of the excitation flux in $L^2(\partial\Om)$.

In the formula for $A_ew$ we now have $v'(0)=0$ and
$|f^{(j)}(t)|\le C(1+t)^3e^{-\rho t}$ for $0\le j\le2$.
With $a=\min\{\rho,c_e\mu_e\}$,~\eqref{eq:semigroupbound} and
the graph norm estimate yield
\[
 \|u_e(t)\|_{H^2(\Om)}
 \le C(1+t)^4e^{-at}\|\varphi\|_{H^{1/2}(\partial\Om)}.
\]
The convolution with $E_e$ contributes at most one additional power
of $1+t$. Thus the trace commutes with the Laplace integral for $s>0$.

The partial sums of~\eqref{eq:encoded-input} vanish at $t=0$ and
converge in $C^2([0,T];H^{1/2}(\partial\Om))$.
Estimate~\eqref{eq:excitation-trace-continuity} allows passage to
the limit in the finite sums of delayed excitation fluxes, giving
\[
 M_e^{D,q}[g](t)
 =\sum_{j:t_j<t}a_jM_e^{D,q}[\varphi_j f](t-t_j).
\]
On $(t_1,t_2)$ only the first profile contributes. Equality of the
two measured fluxes therefore gives equality of the first responses,
initially almost everywhere and then for all positive times by
real-analyticity. Inductively, on $(t_n,t_{n+1})$ we cancel the
first $n-1$ responses and divide by $a_n>0$. The same continuation
argument in the variable $t-t_n$ shows that
\[
 M_e^{D,q}[\varphi_n f](t)=M_e^{\widetilde D,\widetilde q}[\varphi_n f](t)
 \qquad(t>0,\ n\ge1).
\]
For each profile,~\eqref{eq:general-transform}
and~\eqref{eq:joint-observations} give
\[
 \widehat{M_e^{D,q}[\varphi_j f]}(s)
 =\widehat f(s)\bigl(\mathcal N_{D,q}(s)\varphi_j-\varphi_j\bigr),
 \qquad \widehat f(s)=(s+\rho)^{-4}.
\]
Since $\widehat f(s)\ne0$, the two maps agree on each $\varphi_j$
in $L^2(\partial\Om)$ and hence in $H^{3/2}(\partial\Om)$, where
both values lie. Boundedness and density extend the equality to
$H^{1/2}(\partial\Om;\R)$. Complex linearity gives~\eqref{eq:equal-robin-maps}.
\end{proof}

Two distinct positive Laplace parameters suffice to separate
diffusion from absorption. Classical results on boundary determination
for conductivities include~\cite{KohnVogelius1984,Brown2001}.
Here the normalization $b_s=1$ on $\partial\Om$
in~\eqref{eq:positive-solution} lets us apply global conductivity
uniqueness without first recovering any boundary values.

\begin{lemma}\label{lem:two-shift-background}
Let $(D,q)$ and $(\widetilde D,\widetilde q)$ satisfy the coefficient
conditions~\eqref{eq:coeff} on the same smooth domain
$\Om\subset\R^3$, with the same fixed $c_e>0$ and without
prescribed boundary values. If, for two distinct positive
numbers $s_1,s_2$,
\[
 \mathcal N_{D,q}(s_j)=\mathcal N_{\widetilde D,\widetilde q}(s_j),
 \qquad j=1,2,
\]
then $D=\widetilde D$ on $\overline\Om$ and
$q=\widetilde q$ almost everywhere in $\Om$.
\end{lemma}

\begin{proof}
Fix one of the two parameters $s$. For a Dirichlet datum
$\psi\in H^{3/2}(\partial\Om)$, let $v$ solve
$-\nabla\cdot(D\nabla v)+(q+s/c_e)v=0$ with $\tr v=\psi$, and
define its conormal Dirichlet-to-Neumann map by
\[
 \Lambda_{D,q}(s)\psi=D\partial_\nu v
 \in H^{1/2}(\partial\Om).
\]
Coercivity yields a unique weak solution. Testing with $\phi/D$
for $\phi\in H_0^1(\Om)$ gives $\Delta v\in L^2(\Om)$.
Since $\psi\in H^{3/2}(\partial\Om)$, the Dirichlet estimate
of~\cite[Theorem~4.18(i)]{McLean} with $r=0$ applied to $-\Delta+1$
on the nested balls used for~\eqref{eq:robin-H2} gives $v\in H^2(\Om)$.
The Lipschitz trace of $D$ acts by multiplication on
$H^{1/2}(\partial\Om)$, so the Robin datum
$\Lambda_{D,q}(s)\psi+\psi$ belongs to that space. Thus
\[
 \mathcal N_{D,q}(s)
       \bigl(\Lambda_{D,q}(s)\psi+\psi\bigr)=\psi.
\]
Conversely, a Robin solution with zero Dirichlet trace must vanish.
Thus $\mathcal N_{D,q}(s)$ is a bijection from
$H^{1/2}(\partial\Om)$ onto $H^{3/2}(\partial\Om)$, and
\begin{equation}\label{eq:robin-to-conormal}
 \Lambda_{D,q}(s)\psi=\mathcal N_{D,q}(s)^{-1}\psi-\psi.
\end{equation}
Here the last term is viewed in $H^{1/2}(\partial\Om)$ by the
natural embedding. Equality of the Robin maps therefore gives
equality of the conormal Dirichlet-to-Neumann maps.

Let $b_s$ solve~\eqref{eq:positive-solution} with $c=c_e$ and set
$\gamma_s=Db_s^2$. For smooth $\psi$, the function $w=v/b_s\in H^2(\Om)$
solves $\nabla\cdot(\gamma_s\nabla w)=0$ by~\eqref{eq:positive-transform}
and has trace $\psi$. Since $b_s=1$ on $\partial\Om$ and
$D\partial_\nu b_s=\Lambda_{D,q}(s)1$, the conductivity
Dirichlet-to-Neumann map satisfies
\begin{equation}\label{eq:conductivity-map}
 \Lambda_{\gamma_s}\psi
  =\gamma_s\partial_\nu w
  =\Lambda_{D,q}(s)\psi-\psi\,\Lambda_{D,q}(s)1 .
\end{equation}
By~\eqref{eq:robin-to-conormal} and~\eqref{eq:conductivity-map},
the two conductivity maps agree on smooth data. The variational
formulation makes both maps bounded from $H^{1/2}(\partial\Om)$ to
$H^{-1/2}(\partial\Om)$, so they agree on all of $H^{1/2}(\partial\Om)$.

The conductivities are uniformly positive and Lipschitz by the
construction in Lemma~\ref{lem:products}. Applying the global
uniqueness theorem of Caro and Rogers~\cite[Theorem~1.1]{CR}
at each of the two parameters and using continuity yields
\begin{equation}\label{eq:equal-conductivities}
 D b_s^2=\widetilde D\,\widetilde b_s^2
       \quad\text{on }\overline\Om,\qquad s\in\{s_1,s_2\}.
\end{equation}
Positivity gives a common ratio for the two parameters,
\[
 a:=\sqrt{\widetilde D/D}=b_{s_j}/\widetilde b_{s_j},
 \qquad j=1,2.
\]
The quotient on the right belongs to $W^{2,6}(\Om)$ because the
denominator is bounded away from zero and both solutions lie in
that space. Consequently $\nabla\cdot(D\nabla a)\in L^6(\Om)$,
and for either value of $s$ the product rule gives
\[
 \nabla\cdot\bigl(a^2D\nabla(b_s/a)\bigr)
   =a\,\nabla\cdot(D\nabla b_s)-b_s\,\nabla\cdot(D\nabla a).
\]
Substitute $\widetilde D=a^2D$ and $\widetilde b_s=b_s/a$
into the equation for $\widetilde b_s$. Using the equation
for $b_s$ and dividing by $b_s/a$ gives
\begin{equation}\label{eq:two-shift-relation}
 \widetilde q+\frac{s}{c_e}
 =a^2\left(q+\frac{s}{c_e}\right)-a\,\nabla\cdot(D\nabla a)
 \quad\text{a.e.\ in }\Om .
\end{equation}
Subtracting the identities at $s_1$ and $s_2$ gives
$(1-a^2)(s_1-s_2)/c_e=0$ almost everywhere.
Since $a$ is positive and continuous and $s_1\ne s_2$, we have
$a=1$ on $\overline\Om$. Hence $D=\widetilde D$ there, and
\eqref{eq:two-shift-relation} gives $q=\widetilde q$ almost
everywhere in $\Om$.
\end{proof}

The spectral inclusion now transfers the information obtained from
the excitation flux to the emission wavelength.
\begin{theorem}\label{thm:joint-wavelength-backgrounds}
Let $\Theta=(D_e,q_e,D_m,q_m,\theta)$ and
$\widetilde\Theta=(\widetilde D_e,\widetilde q_e,
\widetilde D_m,\widetilde q_m,\widetilde\theta)$ satisfy
Assumption~\ref{ass:joint-background} with the same calibration
$(n,\alpha,v_e^0,v_m^0,\mathsf S_e,\mathsf S_m)$ and the same
propagation speeds $c_e,c_m$. The concentration fields
$\mathbf w$ and $\widetilde{\mathbf w}$ may differ.
If the fluxes for the same encoded illumination $g$ satisfy
\begin{equation}\label{eq:joint-data-equality}
 M_e^{D_e,q_e}[g]=M_e^{\widetilde D_e,\widetilde q_e}[g],\qquad
 M_m^\Theta[g]=M_m^{\widetilde\Theta}[g]
 \quad\text{in }L^2(\partial\Om\times(0,T)),
\end{equation}
then, on $\overline\Om$,
\[
 D_\ell=\widetilde D_\ell,\qquad q_\ell=\widetilde q_\ell,
 \qquad \ell\in\{e,m\}.
\]
Moreover, $K=\widetilde K$ and, for $1\le k\le K$,
\[
 p_k=\widetilde p_k,\qquad
 \lambda_k=\widetilde\lambda_k,\qquad
 \tau_k=\widetilde\tau_k \quad\text{on }\overline\Om.
\]
\end{theorem}
\Needspace{6\baselineskip}
\begin{proof}
By Lemma~\ref{lem:excitation-encoded-map}, the first equality
in~\eqref{eq:joint-data-equality} gives equality of the excitation
Robin-to-Dirichlet maps for every $s>0$. Applying
Lemma~\ref{lem:two-shift-background} at two distinct values yields
$D_e=\widetilde D_e$ on $\overline\Om$ and $q_e=\widetilde q_e$
almost everywhere in $\Om$. The calibration~\eqref{eq:calibrated-spectra}
makes the absorption coefficients continuous, so the latter equality
also holds on $\overline\Om$.

It follows that $\sigma_e=(3D_e)^{-1}-\alpha q_e=\widetilde\sigma_e$.
Since the calibration is common to both candidates,
\[
 \mathsf S_e(\mathbf w-\widetilde{\mathbf w})
 =v_e-\widetilde v_e=0\qquad\text{on }\overline\Om.
\]
The inclusion~\eqref{eq:spectral-inclusion} therefore gives
\[
 v_m-\widetilde v_m
 =\mathsf S_m(\mathbf w-\widetilde{\mathbf w})=0
 \qquad\text{on }E .
\]
Density of $E$ and continuity give $v_m=\widetilde v_m$ on
$\overline\Om$. Hence~\eqref{eq:calibrated-spectra} fixes both
$q_m$ and $D_m$ without requiring $\mathbf w=\widetilde{\mathbf w}$.

With both pairs of optical coefficients fixed, the second equality
in~\eqref{eq:joint-data-equality} is precisely~\eqref{eq:single-equality}.
Theorem~\ref{thm:single-full} gives equality of the component counts,
weights, decay rates, and lifetimes.
\end{proof}

\section{Conclusion}\label{sec:conclusion}

One nonnegative illumination suffices to separate overlapping
fluorescence responses without knowing how many components are
present. Once the kernel is determined, counting components and
recovering their fields require different amounts of information.
To count components, each candidate need only have one point where
all weights are positive and the lifetimes are pairwise distinct.
For recovery of all continuous fields, the requirement that such
points be dense is sharp.

The excitation flux separates diffusion from absorption without
prior boundary information on the diffusion coefficient. The
spectral inclusion extends this identification to the emission
wavelength even when the concentrations are ambiguous. Without
the inclusion, the counterexample in Appendix~\ref{app:optical-ambiguity}
shows that joint recovery can fail for one known lifetime despite
exact measurements of both fluxes under every illumination.

The single illumination encodes countably many spatial profiles.
The proof uses exact data on the entire boundary and analytic
continuation from intervals whose lengths tend to zero.
It gives no stability estimate for noisy measurements.

A first question is whether one can obtain conditional stability
on finite-dimensional classes of mixtures using finitely many
profiles and detectors on part of the boundary. At a fixed noise level,
how does the minimum resolvable separation between two lifetimes
depend on their weights? For joint recovery, it would be useful to
know whether additional wavelengths reduce sensitivity to calibration
errors. A separate question is whether the data determine the local
distribution of lifetimes for countably many components with
summable weights.

\section*{Acknowledgements}
Chunlong Sun is supported by the Fundamental Research Funds for the Central Universities (Grant No. NS2026033) and the Key Laboratory of Nonlinear Analysis $\&$ Applications (Ministry of Education), Central China Normal University, Wuhan 430079, China. 

\appendix
\section{Nonuniqueness without the spectral inclusion}\label{app:optical-ambiguity}

We construct the example in Remark~\ref{rem:optical-ambiguity}.
The aim is to change the absorption coefficient $q_m$ and the weight
$p_1$ while preserving both measured fluxes for every illumination.
On a spherical shell this amounts to preserving two endpoint values
for each spherical harmonic and each positive Laplace parameter.
The same perturbation must work for all of them.

Let $\Om=\{x\in\R^3:1<|x|<\mathrm e\}$, $r=|x|$ and $y=\log r$.
Fix $c_e,c_m>0$, $K=1$ and $\lambda_1=1$. For smooth positive
functions $Q,p$ on $[0,1]$, set
\[
 D_\ell=r^2/c_\ell\quad(\ell\in\{e,m\}),\qquad q_e=1/c_e,\qquad
 q_m=(1+Q(y))/c_m,\qquad p_1(x)=p(y).
\]
Thus $r_\theta(x,s)=p(y)/(s+1)$. We keep $D_e,q_e,D_m$ and
$\lambda_1$ fixed. We first construct two distinct pairs $(Q,p)$
and $(\widetilde Q,\widetilde p)$ with identical data and then
realize both under the same calibration~\eqref{eq:calibrated-spectra}.

Take $g\in C^1([0,\infty);H^{1/2}(\partial\Om))$ with compact
support in time and fix $s>0$. Radial symmetry of the coefficients
decouples the transformed equations in spherical harmonics.
For a harmonic of degree $d$, let $U$ and $V$ denote the corresponding
coefficients of $r^{3/2}\widehat u_e$ and
$(s+1)r^{3/2}\widehat u_m/c_m$, respectively.
On this harmonic, $-\nabla\cdot(r^2\nabla)$ acts in the variable
$y$ as $-\partial_y^2-3\partial_y+d(d+1)$.
Conjugation by $r^{3/2}$ replaces the first derivative term by
$9/4$. The transformed equations of
Corollary~\ref{cor:general-transform} and the emission Robin condition
therefore give
\begin{equation}\label{eq:shell-system}
 -U''=zU,\qquad -V''+(Q-z)V=pU,\qquad
 V'(i)=h_iV(i)\quad(i=0,1),
\end{equation}
where
\[
 z=-s-13/4-d(d+1),\qquad h_0=3/2+c_m,\qquad
 h_1=3/2-c_m/\mathrm e .
\]
The signs of the $c_m$ terms reflect the opposite orientations of
the two outward normals. The excitation field is unchanged, so by
\eqref{eq:joint-observations} it suffices to preserve $V(0)$ and
$V(1)$ for every solution of $-U''=zU$. The degree $d$ and the
Laplace parameter $s$ enter only through $z<0$.

We look for a correction of the form $\widetilde V=V-\Psi^\top J$.
We choose $J$ to vanish at both endpoints, preserving the measured
values. To enforce the new equation and the two Robin conditions,
we then construct $\Psi$ independently of $U,V$ and $z$.
Three auxiliary eigenfunctions provide one free parameter after
the two endpoint constraints are imposed.

Start with $Q=N^2$, where $N>0$ will be chosen below. Choose three
distinct positive eigenvalues $k_j^2$ of $-\partial_y^2$ with the
Robin conditions in~\eqref{eq:shell-system}. Such eigenvalues exist
since $(k^2+h_0h_1)\sin k=k(h_0-h_1)\cos k$ has roots near all
sufficiently large multiples of $\pi$. With the normalization
$\phi_j(0)=1$, the corresponding orthogonal eigenfunctions are
\[
 \phi_j(y)=\cos(k_jy)+(h_0/k_j)\sin(k_jy),\qquad j=1,2,3.
\]
Put $\Phi=(\phi_1,\phi_2,\phi_3)^\top$,
$\omega_j=(N^2+k_j^2)^{1/2}$ and
$H=\operatorname{diag}(\omega_1^2,\omega_2^2,\omega_3^2)$.
Then $\Phi''=(QI-H)\Phi$.

To construct $J$, introduce an auxiliary vector $\chi$ satisfying
\[
 -\chi''-H\chi=p\Phi,\qquad \chi(0)=\chi'(0)=0 .
\]
For a solution of~\eqref{eq:shell-system}, define
$J(y)=\int_0^y\bigl(\chi(t)U(t)+\Phi(t)V(t)\bigr)\dd t$.
The choice of the source $p\Phi$ gives the identity
\begin{equation}\label{eq:shell-wronskian}
 (H-zI)J=\chi U'-\chi'U+\Phi V'-\Phi'V .
\end{equation}
Differentiating the right-hand side cancels the two terms involving
$p\Phi U$ and leaves $(H-zI)J'$. Both sides vanish at $0$, proving
\eqref{eq:shell-wronskian}. At $1$ the Robin conditions give
$\Phi V'-\Phi'V=0$. Since $H-zI$ is invertible for $z<0$, it
suffices to arrange $\chi(1)=\chi'(1)=0$ to obtain $J(1)=0$
simultaneously for all $U,V$ and $z$ under consideration.

\Needspace{9\baselineskip}
The endpoint conditions on $\chi$ impose six linear constraints
on $p$. The representation
\[
 \chi_j(y)=-\frac{1}{\omega_j}\int_0^y
         \sin\bigl(\omega_j(y-t)\bigr)p(t)\phi_j(t)\dd t
\]
and its derivative show that $\chi(1)=\chi'(1)=0$ precisely when
$p$ is orthogonal in $L^2(0,1)$ to the functions
\[
 \phi_j(y)\cos(\omega_jy),\qquad
 \phi_j(y)\sin(\omega_jy),\qquad j=1,2,3.
\]
To meet these conditions with a positive weight, let $P_N$ be the
orthogonal projection onto their span and set $p=1-P_N1$.
Write $d_j=\int_0^1\phi_j^2\dd y$.
As $N\to\infty$, the integrals of the six functions tend to zero
and their Gram matrix, with the cosine terms first, tends to
$\tfrac12\operatorname{diag}(d_1,d_2,d_3,d_1,d_2,d_3)$.
Indeed, the product formulas give terms with frequencies
$\omega_i+\omega_j\to\infty$ and $\omega_i-\omega_j\to0$.
The former vanish upon integration by the Riemann--Lebesgue lemma,
and orthogonality of the $\phi_j$ gives the stated limit for the
latter. The limit is invertible, so the coefficients of $P_N1$ tend
to zero. Uniform boundedness of the six functions gives
$\|P_N1\|_\infty\to0$. Fix $N$ large enough that $p>1/2$ on $[0,1]$.

We next choose $\Psi$ so that the correction preserves the Robin
conditions as well as the endpoint values. For a smooth real vector
function $\Psi$, set $a=\Phi^\top\Psi$ and define
\[
 \widetilde V=V-\Psi^\top J,\qquad
 \widetilde Q=Q-2a',\qquad
 \widetilde p=p+2(\Psi^\top\chi)' .
\]
At either endpoint $i$, $J(i)=\chi(i)=0$ gives
\[
 \widetilde V(i)=V(i),\qquad
 \widetilde V'(i)=V'(i)-a(i)V(i).
\]
In the interior,~\eqref{eq:shell-wronskian} yields
$J''-(H-zI)J=2(\chi'U+\Phi'V)$. Substitution gives
\[
 \begin{aligned}
 -\widetilde V''+(\widetilde Q-z)\widetilde V
   &=pU-2a'V+2\Psi'^\top J'+\Psi^\top\bigl(J''-(H-zI)J\bigr)\\
   &\quad+\bigl(\Psi''+(H-\widetilde Q I)\Psi\bigr)^\top J\\
   &=\widetilde p U+\bigl(\Psi''+(H-\widetilde Q I)\Psi\bigr)^\top J .
 \end{aligned}
\]
Here the coefficient of $V$ cancels because $a=\Phi^\top\Psi$.
Thus both the equation and the Robin conditions will hold if
\begin{equation}\label{eq:shell-correction}
 \Psi''=\bigl((Q-2a')I-H\bigr)\Psi,\qquad a(0)=a(1)=0 .
\end{equation}
These requirements are independent of the illumination and of $z$.

To solve the differential equation in~\eqref{eq:shell-correction},
we adapt a finite-rank transformation from the scalar double
commutation method~\cite{GTcomm}. For a small real diagonal matrix
$C=\operatorname{diag}(\delta_1,\delta_2,\delta_3)$, set
\[
 G(y)=\int_0^y\Phi(t)\Phi(t)^\top\dd t,\qquad
 S=(I+CG)^{-1}C=C(I+GC)^{-1},\qquad \Psi=S\Phi .
\]
The inverses exist uniformly on $[0,1]$ and $S$ is symmetric.
Writing $[H,G]=HG-GH$, we have
\[
 S'=-\Psi\Psi^\top,\qquad
 [H,G]=\Phi\Phi'^\top-\Phi'\Phi^\top,\qquad
 [H,S]=-S[H,G]S .
\]
The first identity follows by differentiating the inverse.
For the second, differentiate both sides and use
$\Phi''=(QI-H)\Phi$ and $\Phi'(0)=h_0\Phi(0)$. The last follows
from $[H,C]=0$. Hence $\Psi'=S\Phi'-a\Psi$ and
$a'=2\Phi'^\top\Psi-a^2$. Differentiating $\Psi'$ gives
\[
 \Psi''=(QI-H)\Psi+(a^2-2\Phi'^\top\Psi-a')\Psi
       =\bigl((Q-2a')I-H\bigr)\Psi ,
\]
as required.

\Needspace{12\baselineskip}
It remains to impose the two endpoint conditions
in~\eqref{eq:shell-correction} while changing both coefficients.
Orthogonality gives $G(1)=\operatorname{diag}(d_1,d_2,d_3)$.
Since $(\phi_j')^2+k_j^2\phi_j^2$ is constant, the Robin conditions
give $b_j:=\phi_j(1)^2=(k_j^2+h_0^2)/(k_j^2+h_1^2)$. Consequently,
\[
 a(0)=\sum_{j=1}^3\delta_j,\qquad
 a(1)=\sum_{j=1}^3\frac{b_j\delta_j}{1+d_j\delta_j}.
\]
To exclude the trivial perturbation, we prescribe
$\sum_j k_j^2\delta_j$ in addition to the endpoint values.
With $\delta=(\delta_1,\delta_2,\delta_3)$, the map
\[
 \delta\longmapsto\left(a(0),a(1),\sum_{j=1}^3 k_j^2\delta_j\right)
\]
has a derivative at zero with rows $(1,1,1)$, $(b_j)_j$ and
$(k_j^2)_j$. These are independent
because the three points $(k_j^2,b_j)$ lie on the strictly convex
graph of $x\mapsto(x+h_0^2)/(x+h_1^2)$ for $x>0$, where
$h_0^2>h_1^2$. The inverse function theorem therefore gives
$\delta$ near zero with image $(0,0,\varepsilon)$ for any
sufficiently small nonzero $\varepsilon$. As $\varepsilon\to0$,
$\widetilde Q$ and $\widetilde p$ converge uniformly to $Q$ and $p$,
so both remain smooth and positive.

To see that both coefficients change, evaluate the derivatives at
$y=0$. From $a'=2\Phi'^\top\Psi-a^2$ and $a(0)=0$ we obtain
$a'(0)=2h_0\sum_j\delta_j=0$. Consequently
$\Psi_j(0)=\delta_j$, $\Psi_j'(0)=h_0\delta_j$, and
$\Psi_j''(0)=-k_j^2\delta_j$, giving $a''(0)=-2\varepsilon$.
The equation for $\chi$ gives
$\chi_j''(0)=-p(0)$, $\chi_j'''(0)=-p'(0)-h_0p(0)$ and
\[
 \chi_j^{(4)}(0)=(Q+2k_j^2)p(0)-p''(0)-2h_0p'(0).
\]
By the product rule, the terms proportional to $\sum_j\delta_j$
vanish and $(\Psi^\top\chi)^{(4)}(0)=8p(0)\varepsilon$. Hence
\[
 (\widetilde Q-Q)'(0)=4\varepsilon,\qquad
 (\widetilde p-p)'''(0)=16p(0)\varepsilon .
\]
Since $p(0)>0$ and $\varepsilon\ne0$, both coefficients change.

For each $s>0$ and each spherical harmonic,
\eqref{eq:shell-correction} makes $\widetilde V$ the solution of
\eqref{eq:shell-system} for $(\widetilde Q,\widetilde p)$ with
the same $U$. Uniqueness follows from coercivity of the shifted
emission problem. Since $\widetilde V$ and $V$ agree at both
endpoints, completeness of the spherical harmonics gives equality
of the transformed emission traces on both spheres. Uniqueness of
the Laplace transform gives equality of the emission fluxes in time.

Every $C^1$ illumination on $[0,T]$ with values in
$H^{1/2}(\partial\Om)$ has a compactly supported $C^1$ extension
to $[0,\infty)$. By causality, the emission flux on $[0,T]$ is
independent of that extension. The excitation equation and its
data are identical for the two candidates, so the excitation
fluxes also agree. In particular, the two pairs give identical
measurements for the encoded illumination~\eqref{eq:encoded-input}.

Finally, we realize the change from $Q=N^2$ to $\widetilde Q$
by redistributing two constituents at fixed total concentration.
Take $n=2$, $\alpha=0$, $\kappa_\ell=c_\ell/(6\mathrm e^2)$ and
\[
 \mathsf S_e=
 \begin{pmatrix}1/(2c_e)&1/(2c_e)\\ \kappa_e&\kappa_e\end{pmatrix},
 \qquad
 \mathsf S_m=
 \begin{pmatrix}1/(2c_m)&3/(2c_m)\\ \kappa_m&\kappa_m\end{pmatrix}.
\]
Choose $v_\ell^0=(\beta_\ell/c_\ell,c_\ell/(3r^2)-\kappa_\ell)^\top$
with $\beta_e=1/2$ and $\beta_m=N^2$.
All entries of the backgrounds and matrices are strictly positive.
For $\mathbf w_\eta=(1/2-\eta,1/2+\eta)^\top$,
\eqref{eq:calibrated-spectra} gives
\[
 q_e=1/c_e,\qquad q_m=(1+N^2+\eta)/c_m,\qquad
 \sigma_\ell=c_\ell/(3r^2),\qquad D_\ell=r^2/c_\ell .
\]
Take $\eta=0$ for the first candidate and $\eta=\widetilde Q-N^2$
for the second. Both concentration fields are strictly positive
when $|\varepsilon|$ is small enough that
$\|\widetilde Q-N^2\|_\infty<1/2$. Both mixtures satisfy
Assumption~\ref{ass:full-spatial}, and both optical coefficient
sets satisfy~\eqref{eq:coeff} and~\eqref{eq:calibrated-spectra}.
However, $\mathsf S_e(-1,1)^\top=0$ whereas
$\mathsf S_m(-1,1)^\top=(1/c_m,0)^\top$.
Thus~\eqref{eq:spectral-inclusion} fails everywhere. The distinct
pairs $(q_m,p_1)$ give identical data for every admissible illumination.

\newcommand{\bibdoi}[1]{\mbox{\href{https://doi.org/#1}{\nolinkurl{https://doi.org/#1}}}}

\end{document}